\documentclass[a4paper,twoside]{article}

\usepackage[margin=25mm,headheight=15pt,headsep=15pt]{geometry}
\usepackage[T1]{fontenc}
\usepackage{lmodern,amsmath,amssymb,amsthm}
\usepackage{microtype,tikz}
\usepackage{fancyhdr,titlesec,enumitem,caption}
\definecolor{ink}{HTML}{154E63}
\usepackage[colorlinks,allcolors=ink,
  pdfusetitle,pdfdisplaydoctitle,bookmarksnumbered]{hyperref}
\usepackage{bookmark}
\makeatletter
\renewcommand{\maketitle}{%
  \thispagestyle{plain}%
  \begingroup\centering
    {\fontsize{17}{22}\selectfont\bfseries\@title\par}
    \vskip 16pt
    \renewcommand{\thefootnote}{\fnsymbol{footnote}}%
    {\large\scshape\textls[70]{\@author}\footnote{\authorcontact}\par}
    \setcounter{footnote}{0}%
    \vskip 5pt
    {\small\@date\par}
  \endgroup
  \vskip 18pt}
\makeatother
\renewenvironment{abstract}
  {\small\begin{list}{}{\setlength{\leftmargin}{1.6em}%
    \setlength{\rightmargin}{\leftmargin}\setlength{\topsep}{0pt}}%
    \item[]\textsc{Abstract.}\enspace\ignorespaces}
  {\end{list}}

\titleformat{\section}{\centering\fontsize{13}{16}\selectfont\scshape}{\thesection.}{.55em}{}
\titleformat{\subsection}{\normalsize\bfseries}{\thesubsection.}{.5em}{}
\titlespacing*{\section}{0pt}{18pt plus 4pt minus 3pt}{9pt}
\titlespacing*{\subsection}{0pt}{12pt plus 2pt minus 2pt}{4pt}
\setlist[enumerate]{label=\textup{(\arabic*)},leftmargin=2em,topsep=5pt,itemsep=3pt,parsep=0pt}
\AddToHook{env/thebibliography/begin}{\small\pdfbookmark[1]{\refname}{references}}
\newcommand{\stackstag}[1]{\href{https://stacks.math.columbia.edu/tag/#1}{Tag~#1}}

\newtheorem{mainthm}{Theorem}

\newtheorem{theorem}{Theorem}[section]
\newtheorem{lemma}[theorem]{Lemma}
\newtheorem{proposition}[theorem]{Proposition}
\newtheorem{corollary}[theorem]{Corollary}
\theoremstyle{definition}
\newtheorem{definition}[theorem]{Definition}
\newtheorem{example}[theorem]{Example}
\theoremstyle{remark}
\newtheorem{remark}[theorem]{Remark}
\numberwithin{equation}{section}
\newcommand{\OO}{\mathcal{O}}
\newcommand{\LL}{\mathcal{L}}
\newcommand{\DD}{\mathfrak{D}}
\newcommand{\GG}{\mathcal{G}}
\newcommand{\EE}{\mathcal{E}}
\newcommand{\II}{\mathcal{I}}
\newcommand{\DetLine}{\mathcal{M}_\pi}

\DeclareMathOperator{\var}{Var}

\title{Riemann--Hurwitz and Geometric Singularities\\ via Arithmetic Tensor Geometry}
\newcommand{\shorttitle}{Riemann--Hurwitz and Geometric Singularities}
\author{Chongning Wang}
\newcommand{\authorcontact}{%
  School of Mathematics and Statistics, Hubei Minzu University, Enshi 445000, P.R. China.\\
  \href{mailto:chongningwang@hbmzu.edu.cn}{\texttt{chongningwang@hbmzu.edu.cn}}}
\date{December 26, 2026}
\newcommand{\leanrepo}[1]{\href{https://github.com/chongningwang/AG-imperfect-fields/tree/main/lean/Ramification}{#1}}
\newcommand{\paperkeywords}{Ramification, Riemann--Hurwitz formula, genus change, delta invariants, Smith normal form}
\hypersetup{pdfkeywords={\paperkeywords},pdfsubject={Algebraic curves and ramification theory}}
\begin{document}
\maketitle

\begin{abstract}
Ramification and inseparable genus change both contribute to the variation of genus under finite covers of regular curves.
For every finite cover $f\colon X\to Y$ of regular projective integral curves over a field $k$, we construct a global loss function $\mathcal L_f$ satisfying
\[
 \chi_k(X)=n_s\chi_k(Y)-\mathcal L_f'(0),
\]
where $n_s$ is the separable degree and $\chi_k$ is the Euler characteristic of the structure sheaf.
This extends the classical Riemann--Hurwitz formula to arbitrary finite covers.

The correction term $\mathcal L_f'(0)$ combines ramification and genus change.
We show how higher derivatives can distinguish these two contributions.
By conductor duality, the higher odd derivatives at zero depend only on $X$ and the inseparable degree $q$.
In characteristic $p>0$, the even derivatives at zero recover all nontrivial ramification indices of a tame separable factor, counted with residue degree multiplicities.

For geometrically integral $X$ and $q>1$, the higher odd derivatives together with $q$ determine the inseparable genus drop modulo $q(p-1)/2$, a sharp refinement of Tate's genus change theorem.
When $q>1+(\mathcal L_f'(0))^2$, the first two derivatives at zero and $q$ determine the full geometric genus drop.
The global loss recovers the geometric delta invariants with multiplicities whenever $2\delta_{\max}<q$.
In characteristic two, the first bound is asymptotically sharp and the second is sharp.
For $q=2$ and every $m\ge1$, we construct degree-four covers with identical loss and arithmetic genus $2m$ but geometric genera ranging from $0$ to $m$.
\par\smallskip\noindent\textsc{Formalization.}\enspace\leanrepo{Lean~4 proofs of Theorems A--C}.
\end{abstract}

\setcounter{tocdepth}{1}

\section{Introduction}
For a proper curve $C$ over a field $k$, write $\chi_k(C)=\chi_k(C,\OO_C)=\dim_k H^0(C,\OO_C)-\dim_k H^1(C,\OO_C)$.
Let $f\colon X\to Y$ be a finite separable cover of degree $n$ between regular projective integral curves over $k$.
The classical Riemann--Hurwitz formula~\cite[Theorem~7.4.16]{Liu}~reads
\begin{equation}\label{eq:classical-rh}
 \chi_k(X)=n\chi_k(Y)
 -\frac12\sum_{P\in X_{\mathrm{cl}}}[\kappa(P):k]d_P,
\end{equation}
where $P$ runs over the closed points of $X$, $\kappa(P)$ is the residue field at $P$ and $d_P$ is the different exponent at $P$.

In characteristic $p>0$, the relative Frobenius $X\to X^{(p)}$ of a smooth projective geometrically integral curve of genus $g>1$ has degree $p$.
Yet $p\chi_k(X^{(p)})-\chi_k(X)=(p-1)(1-g)<0$.
Thus~\eqref{eq:classical-rh} cannot extend to inseparable covers with the total degree and nonnegative local corrections.
Even when $X$ is regular, its Frobenius twist may fail to be normal, and normalization may lower the genus (see Tate~\cite{Tate} and Schr\"oer~\cite{Schroer}).
Can one extend the Riemann--Hurwitz formula to account simultaneously for ramification and genus change?

\subsection{The global loss and the Riemann--Hurwitz formula}\label{subsec:intro-loss}
Our key observation is that both ramification and genus change can be measured by the failure of certain normalization maps to be isomorphisms.
Locally, each gives an inclusion of finite free modules over a discrete valuation ring with finite-length cokernel.
The cokernel length records only the sum of the Smith exponents.
To retain their individual multiplicities, we introduce a loss function motivated by arithmetic tensor geometry~\cite[\S1]{ATG}.

Let $\varphi\colon M\to N$ be a homomorphism of generic rank $r>0$ between finite free modules over a discrete valuation ring $R$ with uniformizer $\pi$.
The \emph{Smith exponents} of $\varphi$ are the integers $0\le a_0\le\cdots\le a_{r-1}$ such that the nonzero diagonal entries of its Smith normal form are $\pi^{a_0},\ldots,\pi^{a_{r-1}}$.
For $\lambda\in\mathbb R$, define the \emph{weighted rank} and the \emph{loss function} of $\varphi$ by
\[
  r_\varphi(\lambda)=\sum_{j=0}^{r-1}e^{-\lambda a_j},
  \qquad
  \LL_\varphi(\lambda)=\log\frac{r}{r_\varphi(\lambda)}.
\]
For fixed $r$, the loss determines the Smith exponents with multiplicity.
It is additive under tensor products and satisfies $\LL_\varphi'(0)=\frac1r\sum_{j=0}^{r-1}a_j$.
If a valuation $v$ assigns the uniformizer $\pi$ the value $c>0$, we write $\LL_{\varphi,v}(\lambda)=\LL_\varphi(c\lambda)$.

Now let $f\colon X\to Y$ be any finite surjective morphism of regular projective integral curves over $k$.
Factor $f$ as
\[
 X\xrightarrow{\pi}Z\xrightarrow{h}Y,
\]
where $Z$ is the normalization of $Y$ in the maximal separable subextension of $k(X)/k(Y)$.
The map $\pi$ is purely inseparable of degree $q$, and $h$ is separable of degree $n_s$.
The Frobenius twist $X^{(q)}$ is the base change $X\times_k k^{1/q}$ after identifying $k^{1/q}$ with $k$ by $a\mapsto a^q$.
When $q>1$, assume for now that $X$ is geometrically integral.
Then $Z$ is the normalization of $X^{(q)}$.

At each closed point $P$ of $Z$, we measure both ramification and genus change using the normalized valuation $v_P$ at $P$.
For $h$ we take the Dedekind embedding $D_P$ of the extension of completed function fields at $P$ and $h(P)$ (see \S\ref{subsec:dedekind}).
Extend $v_P$ to the splitting field used for $D_P$ and denote its valuation ring by $R_P$.
For $\pi$ we take the inclusion $A_P\hookrightarrow B_P$ of completed local rings induced by the normalization $Z\to X^{(q)}$.
For $q>1$, choose a uniformizer $t$ of $B_P$ and let $N_P$ be the extension of this inclusion from $k[[t^q]]$ to $R_P$ (Section~\ref{sec:rh}).
For $q=1$, take $N_P$ to be the identity on $R_P$.
We define the \emph{global loss} of $f$ by
\begin{equation}\label{eq:global-loss}
  \Phi_P=D_P\otimes_{R_P}N_P,
  \qquad
  \LL_f(\lambda):=\sum_{P\in Z_{\mathrm{cl}}}[\kappa(P):k]\,\LL_{\Phi_P,v_P}(\lambda)
  \qquad(\lambda\in\mathbb R),
\end{equation}
where $P$ runs over the closed points of $Z$.
Only finitely many terms contribute.

\begin{mainthm}[Riemann--Hurwitz and genus change, \S\ref{sec:rh}]\label{thm:rh}
Let $f\colon X\to Y$ be a finite surjective morphism of regular projective integral curves over a field $k$, and let $n_s$ be its separable degree.
If $f$ is inseparable, assume that $X$ is geometrically integral.
Then the global loss $\LL_f$ defined in~\eqref{eq:global-loss} is intrinsic and satisfies
\begin{equation}\label{eq:riemann-hurwitz-loss}
 \boxed{\chi_k(X)=n_s\chi_k(Y)-\LL_f'(0)}
 \qquad\text{with}\qquad
 \LL_f'(0)\ge0.
\end{equation}
\end{mainthm}

The Smith exponents of $D_P$, normalized with respect to $v_P$, are symmetric about $d_P(h)/2$, so $\LL_{D_P,v_P}'(0)=d_P(h)/2$.
When $f$ is separable, Theorem~\ref{thm:rh} therefore recovers the classical Riemann--Hurwitz formula~\eqref{eq:classical-rh}.

The correction term can also be interpreted as the global loss in the limit of infinite distance.
If $\LL_{f,d}$ denotes the global loss at distance $d>0$ (see \S\ref{subsec:finite-distance}), then
\[
 \chi_k(X)=n_s\chi_k(Y)-\lim_{d\to\infty}\LL_{f,d}(1).
\]
\par

By additivity under tensor products, $\LL_f=\LL_h+\LL_\pi$.
Can we recover the two summands from $\LL_f$ alone, or even recover individual local invariants?

\subsection{Genus change and geometric singularities}\label{subsec:intro-genus}
Assume that $k$ has characteristic $p>0$, that $X$ is geometrically integral and that $q=p^e>1$.
Write $Z_e$ for the normalization of $X^{(q)}$ and $\pi_e\colon X\to Z_e$ for the map induced by relative Frobenius, so $f=h\circ\pi_e$.
Since $X$ and $Z_e$ are geometrically integral, the genus drop is $\Delta_e=g_X-g_{Z_e}=\chi_k(Z_e)-\chi_k(X)$, where $g_C=\dim_k H^1(C,\OO_C)$.

Let $\bar\nu\colon\widetilde X\to X_{\bar k}$ be the normalization over an algebraic closure of $k$.
The geometric genus of $X$ is $g(\widetilde X)=\dim_{\bar k}H^1(\widetilde X,\OO_{\widetilde X})$.
At the singular points $x_1,\ldots,x_s$ of $X_{\bar k}$ put $\delta_i=\dim_{\bar k}(\bar\nu_*\OO_{\widetilde X}/\OO_{X_{\bar k}})_{x_i}$.
Rosenlicht's genus drop formula~\cite[Corollary to Theorem~11, p.~182]{Rosenlicht} gives $\Delta:=g_X-g(\widetilde X)=\sum_{i=1}^{s}\delta_i$.
In general $\Delta_e\le\Delta$.
Put $\delta_{\max}=\max_i\delta_i$, with $\delta_{\max}=0$ if $X$ is smooth.

To distinguish ramification from genus change, define the \emph{bivariate loss} of $f=h\circ\pi$ (here $\pi=\pi_e$) by
\begin{equation}\label{eq:bivariate-loss}
 \LL_f(\lambda,\mu)=\LL_h(\lambda)+\LL_\pi(\mu)
 \qquad(\lambda,\mu\in\mathbb R).
\end{equation}
Applying Theorem~\ref{thm:rh} to $h$ and $\pi_e$ separately gives
\[
 \frac{\partial\LL_f}{\partial\lambda}(0,0)
 =\frac12\sum_{P\in (Z_e)_{\mathrm{cl}}}[\kappa(P):k]d_P(h),
 \qquad
 \frac{\partial\LL_f}{\partial\mu}(0,0)=\Delta_e.
\]
The diagonal $\LL_f(\lambda,\lambda)=\LL_f(\lambda)$ is the global loss.

The first derivative of the global loss at zero combines ramification and genus change.
Its higher odd derivatives at zero, however, depend only on the inseparable factor.
Indeed, by Theorem~\ref{thm:weighted-rank}\,\textup{(3)}, the symmetry of the Smith exponents of the Dedekind embeddings gives
\[
 \LL_h(\lambda)-\LL_h(-\lambda)=2\LL_h'(0)\lambda
 \qquad(\lambda\in\mathbb R).
\]
In particular, $\LL_h^{(2r+1)}(0)=0$ for every $r\ge1$.
To extract information about the genus drop from the higher odd derivatives of $\LL_f$, put
\begin{equation}\label{eq:even-loss}
 H_f(\lambda)=\LL_f'(\lambda)+\LL_f'(-\lambda)-2\LL_f'(0),
 \qquad R_f=\lim_{\lambda\to+\infty}H_f(\lambda).
\end{equation}
Differentiating the functional equation for $\LL_h$ gives $H_h=0$, so $H_f=H_{\pi_e}$.
By Proposition~\ref{prop:conductor-residue}, $R_f\in\mathbb Z_{\ge0}$.

Tate's theorem~\cite{Tate} gives $(p-1)\mid 2\Delta_e$.
Can the global loss determine the genus drop $\Delta_e$ more precisely, or even recover the individual delta invariants $\delta_i$?

\begin{mainthm}[\S\S\ref{subsec:genus-mod}, \ref{subsec:delta-recovery} and~\ref{subsec:smoothness}]\label{thm:delta}
Let $f=h\circ\pi_e$ be as above, with $X$ geometrically integral.
\begin{enumerate}
  \item For every $q=p^e$ with $e\ge1$, the odd derivatives $\LL_f^{(2r+1)}(0)$ for $r\ge1$ determine $R_f$, which satisfies
    \begin{equation}\label{eq:genus-congruence}
     \boxed{\frac{2\Delta_e}{p-1}\equiv\frac{q-1}{p-1}R_f\pmod q.}
    \end{equation}
    Thus $q$ and these derivatives determine $\Delta_e$ modulo $q(p-1)/2$.
\item Suppose $2\delta_{\max}<\min\{2q,q+p(p-2)\}$.
Then the higher odd derivatives of $\LL_f$ at zero determine $\LL_{\pi_e}$ and the multiset $\{\delta_1,\ldots,\delta_s\}$ without prior knowledge of $q$.
If $X$ is not smooth over $k$, they also determine $q$.
Thus $\LL_f$ determines the bivariate loss.
For fixed $q$, the multiset can be recovered from finitely many odd derivatives at zero starting with the third by solving an explicit system of linear equations.
\item Suppose that $2\delta_{\max}<q(p-1)$.
Then
\[
 X\text{ is smooth over }k
 \quad\Longleftrightarrow\quad
 \LL_f^{(2r+1)}(0)=0\quad\text{for every }r\ge1.
\]
\end{enumerate}
\end{mainthm}

How badly can recovery fail at the boundary of Theorem~\ref{thm:delta}\,\textup{(2)}?
In characteristic two, for every $m\ge1$ we construct $m+1$ degree-four covers of $\mathbb P^1$ with $2\delta_{\max}=q=2$ and identical global loss (Theorem~\ref{thm:degree-four}).
Their sources all have arithmetic genus $2m$, yet their geometric genera are $0,1,\ldots,m$.

If $2g_X<q(p-1)$, then $\Delta_e=\Delta$, and the higher odd derivatives together with $q$ and $g_X$ determine the geometric genus (Corollary~\ref{cor:geometric-genus}).
This bound, the modulus in Theorem~\ref{thm:delta}\,\textup{(1)} and the smoothness bound in part~\textup{(3)} are sharp in every positive characteristic (Proposition~\ref{prop:sharp-modulus}).

How much can one recover from the first two derivatives alone?
When $0<2\Delta_e<q$, these derivatives at zero distinguish $\pi_e$ from every separable cover (Theorem~\ref{thm:separation}).
This bound is sharp in characteristic two.
At $2\Delta_e=q$, a normalized Frobenius and a separable cover can have identical loss functions (\S\ref{subsec:sharp-genus}).

For $f=h\circ\pi_e$ with known inseparable degree $q$, Theorem~\ref{thm:mixed} gives
\[
 \boxed{q>1+(\LL_f'(0))^2
 \quad\Longrightarrow\quad
 \LL_f'(0),\ \LL_f''(0),\ q\ \text{determine }\Delta_e=\Delta.}
\]
The leading coefficient of this quadratic bound is optimal in characteristic two (Theorem~\ref{thm:mixed-sharp}).
\par

\subsection{Recovery under tame ramification}\label{subsec:intro-tame}
The bound in Theorem~\ref{thm:delta}\,\textup{(2)} is sharp for every $q$ in characteristic two and for $q=p^2$ in odd characteristic (Propositions~\ref{prop:sharp-modulus} and~\ref{prop:split}).
In characteristic two, a geometric cusp $y^2=x^{q+1}$ and a wild Artin--Schreier pole of order $q-1$ can contribute the same local loss (Lemma~\ref{lem:matching-factors}).
If $h$ is tame, can we recover the bivariate loss without a bound on $\delta_{\max}$?
Here tameness means that each ramification index is prime to $p$ and each residue extension is separable.

\begin{mainthm}[Recovery under tame ramification, \S\ref{subsec:tame}]\label{thm:recovery}
Let $k$ be a field of characteristic $p>0$.
Among finite covers $f=h\circ\pi$ of regular projective integral curves over $k$ with $h$ tame, the global loss $\LL_f$ determines the two functions $\LL_h$ and $\LL_\pi$ separately, without prior knowledge of either degree.
The even derivatives $\LL_f^{(2r)}(0)$ for $r\ge1$ alone determine $\LL_h$ and the multiset of ramification indices $e_P(h)>1$, each counted with multiplicity $[\kappa(P):k]$.
\end{mainthm}

Example~\ref{ex:etale-wild} shows that the loss need not detect whether $h$ is tame.

Section~\ref{sec:general-rh} extends Theorem~\ref{thm:rh} to arbitrary finite covers of regular projective integral curves (Theorem~\ref{thm:general-rh}).
In this generality, $\LL_f'(0)$ can be negative.
The higher odd derivatives at zero still depend only on $X$ and the inseparable degree of $f$ (Proposition~\ref{prop:general-independence}).

Figure~\ref{fig:proof-dependencies} summarizes the main steps of the proofs.

\begin{center}
\begin{minipage}{\linewidth}
\centering
\captionsetup{type=figure}
\begin{tikzpicture}[
  x=3.89cm,y=-1.78cm,
  result/.style={draw=black!50,rounded corners=2pt,align=center,
    font=\small,text width=3.47cm,minimum height=11mm,inner sep=2pt},
  main/.style={result,draw=black,line width=.8pt,fill=black!7},
  branch/.style={result,draw=ink!65,fill=ink!3},
  uses/.style={->,>=stealth,draw=black!75,semithick,rounded corners=2pt,
    shorten <=1pt,shorten >=1pt}]
\node[result,text width=5.95cm] (dual) at (1.5,-.46) {Weighted rank and loss (\S\ref{subsec:weighted-rank})\\Conductor duality (Theorem~\ref{thm:conductor-duality})};
\node[result] (sep) at (-.055,.36) {Dedekind embedding\\\S\ref{subsec:dedekind}};
\node[result] (ins) at (3.055,.36) {Normalization loss\\\S\ref{subsec:normalization}};
\node[branch,text width=5.95cm] (matching) at (1.5,.36) {Matching local factors\\Lemma~\ref{lem:matching-factors}};
\node[branch,text width=5.95cm] (degreefour) at (1.5,1.18) {Equal losses, different geometric genera\\Theorem~\ref{thm:degree-four}};
\node[main] (rh) at (1.5,2) {\textbf{Theorem~\ref{thm:rh}}\\Riemann--Hurwitz};
\node[result,text width=3.32cm] (general) at (.075,2) {Arbitrary covers\\Theorem~\ref{thm:general-rh}};
\node[result,text width=3.32cm] (poly) at (.075,3.5) {\textls[-15]{Polynomial form of} $\LL_\pi$\\Proposition~\ref{prop:general-independence}};
\node[branch,text width=3.32cm] (bounds) at (2.925,2) {Finite-distance bounds\\Theorem~\ref{thm:finite-distance}};
\node[branch,text width=3.32cm,inner ysep=3.5pt] (mixed) at (2.925,3) {\textls[-20]{Two-derivative recovery}\\and optimality\\Theorems~\ref{thm:mixed}--\ref{thm:mixed-sharp}};
\node[result,text width=3.1cm] (residue) at (.982,3) {Formula for $R_f$\\Proposition~\ref{prop:conductor-residue}};
\node[result,text width=3.1cm] (sym) at (1.94,3) {Functional equation\\Theorem~\ref{thm:inseparable-symmetry}};
\node[result] (geom) at (1.84,4) {Geometric factorization\\Lemma~\ref{lem:geometric-factorization}};
\node[result,text width=3.32cm] (stable) at (2.925,4) {Geometric conductors\\Lemma~\ref{lem:stable-points}};
\node[main] (tame) at (-.055,5) {\textbf{Theorem~\ref{thm:recovery}}\\Tame recovery};
\node[main] (congruence) at (.982,5) {\textbf{Theorem~\ref{thm:delta}\,(1)}\\Genus congruence};
\node[main] (delta) at (2.018,5) {\textbf{Theorem~\ref{thm:delta}\,(2)}\\Recovery of $\delta_i$};
\node[main] (smooth) at (3.055,5) {\textbf{Theorem~\ref{thm:delta}\,(3)}\\Smoothness criterion};
\draw[uses] (dual.west) -| (sep.north);
\draw[uses] (dual.east) -| (ins.north);
\draw[uses,draw=ink!80] (sep) -- (matching);
\draw[uses,draw=ink!80] (ins) -- (matching);
\draw[uses,draw=ink!80] (matching) -- (degreefour);
\draw[uses,draw=ink!80] (rh) -- (degreefour);
\draw[uses] ([yshift=-3mm]sep.east) -| (.59,1.58) -| ([xshift=-14mm]rh.north);
\draw[uses] ([yshift=-3mm]ins.west) -| (2.41,1.58) -| ([xshift=14mm]rh.north);
\draw[uses] (rh) -- (general);
\draw[uses] (general) -- (poly);
\draw[uses] (poly.south) -- (poly.south |- tame.north);
\draw[uses] ([xshift=-16mm]sep.south) -- ([xshift=-16mm]tame.north);
\draw[uses,draw=ink!80] (rh) -- (bounds);
\draw[uses,draw=ink!80] (bounds) -- (mixed);
\draw[uses] ([xshift=-10mm]rh.south) -- (residue.north);
\draw[uses] (residue) -- (sym);
\draw[uses,preaction={draw=white,line width=3pt,arrows=-}]
  ([xshift=-13mm]ins.south) -- (2.62,1.53) -- (2.21,1.81) -- (2.21,2.53) -- ([xshift=6mm]sym.north);
\draw[uses] (residue.south) -- (residue.south |- congruence.north);
\draw[uses] ([xshift=8mm]residue.south) -- ([xshift=8mm]residue.south |- 1,4.5) -| ([xshift=-14mm]delta.north);
\draw[uses] ([xshift=16mm]ins.south) -- ([xshift=16mm]ins.south |- 3,3.53) -| ([xshift=11mm]stable.north);
\draw[uses] ([xshift=8mm]geom.south) -- ([xshift=8mm]geom.south |- delta.north);
\draw[uses] ([xshift=5mm]stable.south) -- ([xshift=5mm]stable.south |- smooth.north);
\draw[uses] ([xshift=10mm]sym.south) -- ++(0,.18) -| (2.39,4.5) -| ([xshift=-13mm]smooth.north);
\draw[uses,preaction={draw=white,line width=3pt,arrows=-}] (stable) -- (geom);
\end{tikzpicture}
\caption{Logical dependencies among the main results.}\label{fig:proof-dependencies}
\end{minipage}
\end{center}

\par\medskip\noindent\textbf{Use of AI.}\enspace
This work began with a question whether arithmetic tensor geometry could be applied to study algebraic geometry over imperfect fields.
After several exchanges with the AI, I realized that a generalization of the Riemann--Hurwitz formula could serve as a starting point.
I focused primarily on developing the mathematical ideas, selecting the results, and shaping the exposition.
Proofs were generated by GPT-6.3 Astra and partially revised by the author.

\section{Loss functions and their symmetries}\label{sec:prelim}

\subsection{Weighted rank and loss of a linear map}\label{subsec:weighted-rank}
Let $R$ be a discrete valuation ring with fraction field $K$, maximal ideal $\mathfrak m$ and residue field $\kappa$.
Let $\varphi\colon M\to N$ be a morphism of vector bundles on $\operatorname{Spec} R$ with image sheaf $E$ of rank $r>0$.
Since $E$ is torsion-free, it is a vector bundle.
We filter its special fibre $V=E/\mathfrak m E$ by order of vanishing in $N$, setting
\[
 F^nV=\operatorname{im}\bigl(E\cap\mathfrak m^n N\longrightarrow V\bigr)
 \qquad(n\ge0).
\]
In particular, $F^0V=V$ and $F^1V$ is the kernel of $V\to N/\mathfrak m N$.
For $n\ge0$, put $m_n=\dim_\kappa(F^nV/F^{n+1}V)$.
We call $n$ a \emph{jump} of multiplicity $m_n$ if $F^nV\ne F^{n+1}V$.

To see that the filtration is finite, let $S=(E\otimes_R K)\cap N$ be the saturation of $E$ in $N$.
Since $S/E$ is a finitely generated torsion $R$-module, there exists an integer $c\ge0$ such that $\mathfrak m^c S\subseteq E$.
By saturation, $E\cap\mathfrak m^{c+1}N\subseteq\mathfrak m^{c+1}S\subseteq\mathfrak m E$, so $F^{c+1}V=0$.

\begin{definition}[Weighted rank and loss]\label{def:loss}
Let $P_\varphi(T)=\sum_{n\ge0}m_nT^n$ be the Hilbert series of the associated graded space $\operatorname{gr}_F V$.
Since the filtration is finite, $P_\varphi$ is a polynomial with $P_\varphi(1)=\dim_\kappa V=r$.
For $\lambda\in\mathbb R$, the \emph{weighted rank} and the \emph{loss function} of $\varphi$ are
\[
 r_\varphi(\lambda)=P_\varphi(e^{-\lambda}),
 \qquad
 \LL_\varphi(\lambda)=-\log\frac{P_\varphi(e^{-\lambda})}{P_\varphi(1)}.
\]
If $v$ is a valuation of $K$ with valuation ring $R$ and $v(\pi)=c>0$ for a uniformizer $\pi$ of $R$, we write $\LL_{\varphi,v}(\lambda)=\LL_\varphi(c\lambda)$.
\end{definition}

Since $r_\varphi$ is a finite sum of exponentials and is strictly positive, both functions are real analytic on $\mathbb R$.
The weighted rank interpolates between the generic and special ranks of $\varphi$,
\[
 r_\varphi(0)=\operatorname{rank}_K(\varphi_K)=r,
 \qquad
 \lim_{\lambda\to\infty}r_\varphi(\lambda)=\operatorname{rank}_\kappa(\varphi_\kappa)=m_0.
\]

Choose a uniformizer $\pi$ of $R$ and a Smith basis $(e_j)$ of $N$ in which $E$ has basis $\pi^{a_0}e_0,\ldots,\pi^{a_{r-1}}e_{r-1}$, with $0\le a_0\le\cdots\le a_{r-1}$.
Then
\[
 E\cap\mathfrak m^n N=\bigoplus_{j=0}^{r-1}R\pi^{\max\{a_j,n\}}e_j.
\]
Modulo $\mathfrak m E$, precisely the terms with $a_j\ge n$ survive.
Thus $m_n=\#\{j:a_j=n\}$, so the filtration jumps counted with multiplicity are the Smith exponents $a_j$ and $P_\varphi(T)=\sum_{j=0}^{r-1}T^{a_j}$.
Since Smith bases extend under scalar extension, $\LL_{\varphi,v}$ is unchanged on passing to a discrete valuation ring $R'$ with valuation $v'$ extending $v$.

\begin{remark}\label{rem:weighted-rank}
The weighted rank satisfies three rules motivated by arithmetic tensor geometry for two points at unit distance~\cite[Definition~1.2]{ATG}.
For the normalized valuation $v$ of $K$ and every $\lambda>0$, we have
\[
\begin{aligned}
 r_c(\lambda)&=e^{-\lambda v(c)},\\
 r_{A\varphi B}(\lambda)&\le r_\varphi(\lambda),\\
 r_{\varphi\oplus\psi}(\lambda)&=r_\varphi(\lambda)+r_\psi(\lambda),
\end{aligned}
\]
where $c\in R\setminus\{0\}$ acts on $R$ by multiplication and all maps are between finite free $R$-modules, with $A\varphi B\ne0$ and $\psi\ne0$.

The inequality follows since each Smith exponent of $A\varphi B$, in increasing order, is at least the corresponding exponent of $\varphi$.
By Smith normal form and real analyticity, these rules uniquely determine the weighted rank and hence the loss on $\mathbb R$.

The geometric value uses the trivial valuation and thus records only the generic rank.
For $\lambda>0$, the local value uses the rescaled valuation $\lambda v$, giving each order of vanishing $n$ the weight $e^{-\lambda n}$.
Thus
\[
 \LL_\varphi(\lambda)=
 \underbrace{\log r_\varphi(0)}_{\text{geometric value}}
 -
 \underbrace{\log r_\varphi(\lambda)}_{\text{local value at }\lambda v}.
\]

For two points at distance $d>0$, the direct sum rule of~\cite[Definition~1.2]{ATG} assigns the value $d\log\sum_j e^{b_j/d}$ to a direct sum of terms of values $b_j$.
In Smith normal form the nonzero summands have geometric value zero and local values $-\lambda v(\pi^{a_j})$.
Their direct sum therefore has loss
\[
 \LL_{\varphi,v,d}(\lambda)
 =d\log r-d\log\sum_{j=0}^{r-1}e^{-\lambda v(\pi^{a_j})/d}
 =d\LL_{\varphi,v}(\lambda/d).
\]
\par
\end{remark}

\begin{proposition}\label{prop:loss}
Let $\varphi\colon M\to N$ be a homomorphism of generic rank $r>0$ between finite free modules over the discrete valuation ring $R$.
Let $a_0\le\cdots\le a_{r-1}$ be the jumps of $F^\bullet V$ counted with multiplicity, and put $\bar a=\frac1r\sum_{j=0}^{r-1}a_j$.
\begin{enumerate}
\item We have
\[
 \LL_\varphi'(0)=\bar a,\qquad
 r-\operatorname{rank}_\kappa(\varphi_\kappa)
 \le \operatorname{length}_R\bigl((\operatorname{coker}\varphi)_{\mathrm{tors}}\bigr)
 =r\bar a.
\]
Equality holds if and only if $a_j\in\{0,1\}$ for all $j$, or equivalently, if $\mathfrak m$ annihilates the torsion submodule.
\item $\displaystyle -\LL_\varphi''(0)=\frac1r\sum_{j=0}^{r-1}(a_j-\bar a)^2.$
\item For any other nonzero homomorphism $\psi$ of finite free $R$-modules and every $\lambda\in\mathbb R$, we have
\[
\begin{aligned}
 r_{\varphi\otimes_R\psi}(\lambda)
 &{}=r_\varphi(\lambda)r_\psi(\lambda),\\
 \LL_{\varphi\otimes_R\psi}(\lambda)
 &=\LL_\varphi(\lambda)+\LL_\psi(\lambda).
\end{aligned}
\]
\end{enumerate}
\end{proposition}

\begin{proof}
Differentiating $\LL_\varphi(\lambda)=-\log\bigl(\frac1r\sum_j e^{-\lambda a_j}\bigr)$ at zero gives the formulas for the first two derivatives.
By Smith normal form, the rank drops by $\#\{j:a_j>0\}$ and the torsion submodule of the cokernel is $\bigoplus_j R/(\pi^{a_j})$, of length $\sum_j a_j$.
These quantities agree exactly when every $a_j$ is zero or one, equivalently when $\mathfrak m$ annihilates the torsion submodule.

If $\psi$ has Smith exponents $c_k$, tensoring Smith bases gives the exponents $a_j+c_k$ for $\varphi\otimes_R\psi$.
Hence weighted ranks multiply and losses add.
\end{proof}

\subsection{Conductor duality and the functional equation}\label{subsec:conductor-duality}
Let $R$ be a discrete valuation ring with fraction field $K$.
Let $A\subseteq B$ be commutative $R$-algebras, both free of rank $n>0$ over $R$.
Recall that $A$ is Gorenstein over $R$ if and only if $\operatorname{Hom}_R(A,R)$ is invertible over $A$ (see~\cite[\stackstag{0C16}]{StacksGorenstein}).
Since $A$ is semilocal, this is equivalent to freeness of rank one.
Fix a uniformizer $\pi$ of $R$ and define the \emph{conductor} $\mathfrak c$ of $A$ in $B$ and the integer $m$ by
\[
 \mathfrak c=\{x\in B:xB\subseteq A\},\qquad
 m=\min\{j\ge0:\pi^jB\subseteq A\}.
\]
The conductor $\mathfrak c$ is the largest ideal of $B$ contained in $A$, and hence is also an ideal of $A$.

When $A$ is a one-dimensional Gorenstein local domain with finite normalization $B$, classical conductor duality identifies $A/\mathfrak c$ with the Matlis dual of $B/A$ (see~\cite[p.~14]{Ramanujam}).
Let $a_0\le\cdots\le a_{n-1}$ be the Smith exponents of $\varphi\colon A\hookrightarrow B$.
With respect to the normalized valuation of $R$, write $\LL_{B/A}=\LL_\varphi$.
To express the symmetry of the Smith exponents about $m/2$ as a functional equation, we define the \emph{centered weighted rank} by
\[
 \Xi_{B/A}(z)=\frac1n\sum_{j=0}^{n-1}e^{(m/2-a_j)z},\qquad z\in\mathbb C.
\]
For $\lambda\in\mathbb R$, we have
\[
 \LL_{B/A}(\lambda)=\frac{m\lambda}{2}-\log\Xi_{B/A}(\lambda).
\]

\begin{theorem}\label{thm:conductor-duality}
Suppose $A$ is Gorenstein over $R$.
\begin{enumerate}
\item The inclusions $\mathfrak c\subseteq A$ and $A\subseteq B$ have the same Smith exponents, and
\[
 2\Xi_{B/A}'(0)=\frac1n\operatorname{length}_R(\mathfrak c/\pi^mB).
\]
\item The following conditions are equivalent.
\begin{enumerate}[label=\textup{(\roman*)}]
\item $\mathfrak c=\pi^mB$.
\item $a_j+a_{n-1-j}=m$ for every $0\le j<n$.
\item $\Xi_{B/A}(z)=\Xi_{B/A}(-z)$ for every $z\in\mathbb C$.
\item $\LL_{B/A}(\lambda)-\LL_{B/A}(-\lambda)=m\lambda$ for every $\lambda\in\mathbb R$.
\item $\LL_{B/A}^{(2r+1)}(0)=0$ for every $r\ge1$.
\end{enumerate}
\item If $\pi\mathfrak c\subseteq\pi^mB$, then
\begin{equation}\label{eq:conductor-duality}
 a_j+a_{n-1-j}\in\{m-1,m\}\qquad(0\le j<n).
\end{equation}
Exactly $\operatorname{length}_R(\mathfrak c/\pi^mB)$ indices give the smaller sum.
\end{enumerate}
\end{theorem}
\begin{proof}
\textup{(1)} We adapt the conductor duality argument of Fanelli--Schr\"oer~\cite[Proposition~A.2]{FS} to $R$-lattices.
Choose an $A$-module generator $\rho$ of $\operatorname{Hom}_R(A,R)$.
The pairing $(x,y)\mapsto\rho(xy)$ identifies $A$ with its dual.
Extend $\rho$ to $A\otimes_R K=B\otimes_R K$ and write $B^\vee$ for the dual lattice of $B$.
Since $AB=B$ and $A$ is self-dual, we have
\[
 x\in B^\vee\quad\Longleftrightarrow\quad
 \rho(xba)\in R\ \text{for all }b\in B,\ a\in A
 \quad\Longleftrightarrow\quad xB\subseteq A.
\]
Thus $B^\vee=\mathfrak c$, so $\mathfrak c\subseteq A$ is dual to $A\subseteq B$.
Transposition preserves Smith exponents, giving the first assertion.
Taking lengths in $\pi^mB\subseteq\mathfrak c\subseteq A\subseteq B$ gives
\[
 \operatorname{length}_R(\mathfrak c/\pi^mB)
 =nm-2\sum_{j=0}^{n-1}a_j=2n\Xi_{B/A}'(0).
\]

\noindent\textup{(2)} In a Smith basis for $A\subseteq B$, the exponents of $\pi^mB\subseteq A$ in increasing order are $m-a_{n-1-j}$.
Thus \textup{(i)} implies \textup{(ii)} by part~\textup{(1)}.
Under \textup{(ii)}, replacing $z$ by $-z$ reverses the summands of $\Xi_{B/A}$, giving \textup{(iii)}.
Taking logarithms on the real axis gives \textup{(iv)}, which implies \textup{(v)} by differentiation.

Conversely, under \textup{(v)}, real analyticity gives
\[
 \LL_{B/A}(\lambda)-\LL_{B/A}(-\lambda)=2\lambda\LL_{B/A}'(0).
\]
The extreme Smith exponents are $0$ and $m$ since $1\in A\setminus\pi B$ and $\pi^m$ is the least power of $\pi$ annihilating $B/A$.
Hence $\LL_{B/A}'(\lambda)$ and $\LL_{B/A}'(-\lambda)$ tend to $0$ and $m$, respectively, as $\lambda\to+\infty$.
Differentiating the displayed identity and taking this limit gives $2\LL_{B/A}'(0)=m$.
Thus $\Xi_{B/A}'(0)=0$, and part~\textup{(1)} gives \textup{(i)}.

\noindent\textup{(3)} Put $M=A/\pi^mB$.
Reduction and multiplication by $\pi$ give surjections
\[
 M\twoheadrightarrow A/\mathfrak c\twoheadrightarrow\pi M,
\]
where the second map is well defined since $\pi\mathfrak c\subseteq\pi^mB$.
For a finite length $R$-module $D$, the dimension of $\pi^{i-1}D/\pi^iD$ over $\kappa$ counts the elementary divisor exponents at least $i$.
Thus a surjection cannot increase the ordered exponents, padded with zeros to length $n$.
Comparing the three lists as in parts~\textup{(1)} and~\textup{(2)} gives
\[
 m-a_{n-1-j}\ge a_j\ge\max\{m-a_{n-1-j}-1,0\}.
\]
Summing $m-a_{n-1-j}-a_j$ gives $\operatorname{length}_R M-\operatorname{length}_R(A/\mathfrak c)=\operatorname{length}_R(\mathfrak c/\pi^mB)$.
\end{proof}

\subsection{The Dedekind embedding}\label{subsec:dedekind}

Let $E/F$ be a finite separable extension of complete discretely valued fields, and let $L/F$ be a finite Galois extension containing $E$.
Put $m=[E:F]$ and let $\sigma_1,\ldots,\sigma_m$ be the distinct $F$-embeddings of $E$ into $L$.
Consider the map
\[
 D_{E/F}\colon \OO_L\otimes_{\OO_F}\OO_E
 \longrightarrow \OO_L^m,\qquad
 a\otimes b\longmapsto \bigl(a\sigma_1(b),\ldots,a\sigma_m(b)\bigr).
\]
Since $L$ splits $E/F$, tensoring $D_{E/F}$ with $L$ over $\OO_L$ gives the Dedekind isomorphism $L\otimes_F E\simeq L^m$.
Both modules are free of rank $m$ over $\OO_L$, so $D_{E/F}$ is injective.
Following K\"unzer and Weber~\cite{KW}, we call $D_{E/F}$ the \emph{Dedekind embedding}.
Its target is normal and finite over the source, hence is the normalization of the source.
Let $v_L$ and $v_E$ denote the normalized valuations of $L$ and $E$, respectively.
We also write $v_E$ for its unique extension to $L$, given by $v_E=v_L/e(L/E)$, where $e(L/E)$ is the ramification index.
We write $\LL_{E/F}=\LL_{D_{E/F},v_L}$ for the loss with respect to $v_L$.

By Dedekind's lemma on the linear independence of field embeddings, the rank of $D_{E/F}$ on the special fibre equals the number of distinct induced embeddings $\bar\sigma_i\colon\kappa_E\to\kappa_L$.

Following~\cite[Chapter III]{Serre}, write $\DD_{E/F}$ for the different and $d_{E/F}=v_E(\DD_{E/F})$ for its exponent.

For the chosen splitting field $L$, let $a_0\le\cdots\le a_{m-1}$ be the Smith exponents of $D_{E/F}$.
In the notation of Definition~\ref{def:loss}, we write
\[
 P_{E/F}(T)=P_{D_{E/F}}(T)=\sum_{j=0}^{m-1}T^{a_j},\qquad
 P_{E/F}(e^{-\lambda})=m e^{-\LL_{E/F}(\lambda)}.
\]

\begin{lemma}\label{lem:rank-factorization}
Suppose that $\OO_E$ is monogenic over $\OO_F$, and choose $\theta\in\OO_E$ such that $\OO_E=\OO_F[\theta]$.
For $r\ge1$, let $c_r$ be the number of distinct residues of the conjugates of $\theta$ modulo $\mathfrak m_L^r$.
Then
\begin{equation}\label{eq:conjugate-smith}
 a_j=\sum_{r\ge1}\left\lfloor\frac{j}{c_r}\right\rfloor
 \qquad(0\le j<m).
\end{equation}
List the distinct values of $1,c_1,c_2,\ldots$ as $1=d_0<d_1<\cdots<d_h=m$.
Then
\begin{equation}\label{eq:rank-factorization}
 P_{E/F}(T)=\prod_{i=0}^{h-1}
 \left(\sum_{b=0}^{d_{i+1}/d_i-1}T^{b a_{d_i}}\right).
\end{equation}
In particular, every complex root of $P_{E/F}$ is a root of unity.
\end{lemma}
\begin{proof}
In the power basis of $\OO_E$, the Dedekind matrix is the Vandermonde matrix on the conjugates of $\theta$.
The transitive action of $\operatorname{Gal}(L/F)$ preserves each congruence relation, so all classes at a given level have the same size.
Each class at level $r$ therefore splits into $c_{r+1}/c_r$ classes at the next level, and $c_r=m$ for all sufficiently large $r$.
Label the conjugates $x_0,\ldots,x_{m-1}$ so that $x_i\equiv x_j\bmod\mathfrak m_L^r$ exactly when $i\equiv j\bmod c_r$.
Indeed, starting with one class at level zero, label the subclasses of each class by the lifts of its label to the next modulus.

Among $x_0,\ldots,x_{j-1}$, exactly $\lfloor j/c_r\rfloor$ are congruent to $x_j$ at level $r$, and at least that many are congruent to any later $x_i$.
Thus this ordering minimizes $\sum_{k<j}v_L(x_i-x_k)$ at $i=j$ among $i\ge j$.
By K\"unzer and Weber~\cite[Lemma~1.12]{KW}, $a_j=\sum_{k<j}v_L(x_j-x_k)$, which gives~\eqref{eq:conjugate-smith} by counting matches at each level.

Since $d_i\mid d_{i+1}$, each $0\le j<m$ has a unique expansion
$j=\sum_{i=0}^{h-1}b_i d_i$ with $0\le b_i<d_{i+1}/d_i$.
For $c_r=d_\ell$, the terms with $i<\ell$ sum to less than $c_r$, while all remaining terms are divisible by $c_r$.
Thus~\eqref{eq:conjugate-smith} gives $a_j=\sum_i b_i a_{d_i}$.
Summing $T^{a_j}$ over the independent choices of the $b_i$ gives the product.
Each factor is either constant or a geometric sum in a positive power of $T$, proving the assertion about its roots.
\end{proof}

\begin{theorem}\label{thm:weighted-rank}
Put $s=e(L/E)d_{E/F}$.
Then the centered weighted rank of the Dedekind embedding is given by
\[
 \Xi_{E/F}(z)=\frac{e^{sz/2}}{m}P_{E/F}(e^{-z})
 =\frac1m\sum_{j=0}^{m-1}e^{(s/2-a_j)z},\qquad z\in\mathbb C.
\]
\begin{enumerate}
\item The Smith exponents satisfy $a_j+a_{m-1-j}=s$ for $0\le j<m$, and
\[
 \Xi_{E/F}(z)=\Xi_{E/F}(-z).
\]
\item Suppose that $\OO_E$ is monogenic over $\OO_F$ or that $\kappa_E/\kappa_F$ is separable.
Then every zero of $\Xi_{E/F}$ lies in $2\pi i\mathbb Q$ and hence on the imaginary axis.
\item For every $\lambda\in\mathbb R$,
\[
 \LL_{E/F}(\lambda)-\LL_{E/F}(-\lambda)=s\lambda.
\]
In particular,
\[
 \LL_{E/F}'(0)=\frac{s}{2},\qquad
 \LL_{E/F}^{(2r+1)}(0)=0\quad(r\ge1).
\]
\end{enumerate}
\end{theorem}
\begin{proof}
\textup{(1)} Put $R=\OO_L$, $B=R^m$ and $A=\operatorname{im}(D_{E/F})\subseteq B$.
Choose a generator $\delta$ of the different $\DD_{E/F}$ and put $u=(\sigma_1(\delta),\ldots,\sigma_m(\delta))$.
The trace dual of $\OO_E$ over $\OO_F$ is $\delta^{-1}\OO_E$.
After extension of scalars to $R$, the trace pairing becomes the dot product on $L^m$, so the dual of $A$ under this product is $u^{-1}A$.
Thus the pairing
\[
 (x,y)\longmapsto\sum_{i=1}^m\frac{x_i y_i}{\sigma_i(\delta)}
\]
identifies $A$ with its dual and gives $B^\vee=uB$.
In particular $A$ is Gorenstein over $R$, and its conductor is $uB=\mathfrak m_L^s B$ since each component of $u$ has valuation $s$.
The least integer $j$ with $\mathfrak m_L^j B\subseteq A$ is therefore $s$, so $\Xi_{E/F}=\Xi_{B/A}$.
Theorem~\ref{thm:conductor-duality}\,\textup{(2)} gives $a_j+a_{m-1-j}=s$ and hence $P_{E/F}(T)=T^sP_{E/F}(T^{-1})$ and $\Xi_{E/F}(z)=\Xi_{E/F}(-z)$.

\noindent\textup{(2)} By~\eqref{eq:rank-factorization}, every root of $P_{E/F}$ is a root of unity in the monogenic case.
Suppose now that $\kappa_E/\kappa_F$ is separable.
Hensel's lemma lifts a primitive element of the residue extension to give an unramified subextension $F_0/F$ with $\kappa_{F_0}=\kappa_E$.
The embeddings of $F_0$ have distinct reductions, so $\OO_L\otimes_{\OO_F}\OO_{F_0}$ splits as a product of copies of $\OO_L$.
Thus $D_{E/F}$ splits into conjugate blocks with the same Smith exponents as $D_{E/F_0}$, giving
\begin{equation}\label{eq:unramified-blocks}
 P_{E/F}(T)=[F_0:F]P_{E/F_0}(T).
\end{equation}
Since $E/F_0$ is totally ramified, the first $[E:F_0]$ powers of any uniformizer of $E$, starting with $1$, form an integral basis by their distinct valuations modulo $[E:F_0]$.

Thus in either case $\Xi_{E/F}(z)=0$ implies that $e^{-z}$ is a root of unity, or equivalently $z\in2\pi i\mathbb Q$.

\noindent\textup{(3)} Theorem~\ref{thm:conductor-duality}\,\textup{(2)} also gives the functional equation for $\LL_{E/F}$ and hence the formulas for its odd derivatives.
\end{proof}

\begin{corollary}\label{cor:ramification-groups}
Suppose that $E/F$ is totally ramified and Galois, and take $L=E$.
Then the weighted rank polynomial $P_{E/F}$ determines the orders of all the lower ramification groups of $E/F$.
\end{corollary}
\begin{proof}
Put $G=\operatorname{Gal}(E/F)$.
Recall from~\cite[Chapter~IV]{Serre} that the lower ramification groups are defined by
\[
 G_i=\{\sigma\in G:v_E(\sigma(x)-x)\ge i+1
 \text{ for every }x\in\OO_E\}\qquad(i\ge0).
\]
Let $\theta$ be a uniformizer of $E$.
Since $\OO_E=\OO_F[\theta]$, the group $G_{r-1}$ is precisely the stabilizer of $\theta\bmod\mathfrak m_E^r$ for every $r\ge1$.
Hence $c_r=[G:G_{r-1}]$ by the orbit--stabilizer theorem.
The polynomial $P_{E/F}$ determines $m=P_{E/F}(1)$ and the ordered Smith exponents $a_0,\ldots,a_{m-1}$, counted with multiplicity.
Taking successive differences in~\eqref{eq:conjugate-smith} gives
\[
 a_j-a_{j-1}=\#\{r\ge1:c_r\mid j\}\qquad(1\le j<m).
\]
For $j=1,\ldots,m-1$ in turn, subtracting the counts already found for the proper divisors of $j$ gives the number of levels with $c_r=j$.
Since the $c_r$ are nondecreasing and eventually equal to $m$, this determines the entire sequence and hence $|G_{r-1}|=m/c_r$ for every $r\ge1$.
\end{proof}

\subsection{Normalization under purely inseparable base change}\label{subsec:normalization}
Let $B$ be a complete discrete valuation ring containing a field $k$ of characteristic $p>0$, with residue field $\kappa_B$ of finite degree $d=[\kappa_B:k]$.
Let $A\subseteq B$ be a $k$-subalgebra with $\dim_k(B/A)<\infty$ and fix a power $q$ of $p$ such that $B^q\subseteq A$.
Choose a uniformizer $t$ of $B$.
Since $t^q\in A$, multiplication by $t^q$ induces an endomorphism of the finite-dimensional $k$-vector space $B/A$.
Let $g\in k[T]$ be its characteristic polynomial.
By the Cayley--Hamilton theorem, $g(t^q)B\subseteq A$.
Writing $g(T)=T^r h(T)$ with $h(0)\ne0$, we see that $h(t^q)$ is a unit in $B$, so $t^{qr}B\subseteq A$.
Hence $A$ is closed in the $\mathfrak m_B$-adic topology and contains the closure $R=k[[t^q]]$ of $k[t^q]$ in $B$.
Write $\varphi\colon A\hookrightarrow B$ for the inclusion of $R$-modules.
Let $v_B$ and $v_R$ be the normalized valuations of $\operatorname{Frac}(B)$ and $\operatorname{Frac}(R)$, respectively.
Since $v_B(t)=1$ and $v_R(t^q)=1$, the restriction of $v_B$ to $\operatorname{Frac}(R)$ is $qv_R$.
We define the \emph{normalization loss} by
\[
 \LL_{B/A}^{(q)}(\lambda)=\LL_{\varphi,v_B}(\lambda)=\LL_{B/A}(q\lambda).
\]

\begin{lemma}\label{lem:intrinsic-loss}
The rings $A$ and $B$ are free of rank $qd$ over $R$.
For fixed $q$ the Smith exponents of $A\hookrightarrow B$ over $R$ are independent of the uniformizer $t$, and
\begin{equation}\label{eq:normalization-colength}
 d\,(\LL_{B/A}^{(q)})'(0)=\dim_k(B/A).
\end{equation}
\end{lemma}
\begin{proof}
The $q$ successive quotients in the filtration of $B/t^qB$ by powers of $t$ are copies of $\kappa_B$.
Lift a $k$-basis of $B/t^qB$ to $B$.
Successive reduction modulo $t^q$ and division by $t^q$ express every element of $B$ as a convergent $R$-linear combination of the lifts.
A nonzero relation would, after dividing out the largest common power of $t^q$, contradict independence modulo $t^q$.
Thus $B$ is free of rank $qd$.
Since $B/A$ is finite-dimensional over $k$, it is torsion over $R$, so $A$ is free of the same rank.

For $j\ge0$, put $b_j=\dim_k B/(A+\mathfrak m_B^{qj})$.
If $a_\ell$ are the Smith exponents, then $b_j=\sum_\ell\min(a_\ell,j)$, so $b_{j+1}-b_j$ counts the exponents greater than $j$.
Together with the rank, these intrinsic dimensions determine the entire list.
By Proposition~\ref{prop:loss}\,\textup{(1)} and the rescaling by $q$, we have $d\,(\LL_{B/A}^{(q)})'(0)=\sum_\ell a_\ell=\dim_k(B/A)$.
\end{proof}

To apply Theorem~\ref{thm:conductor-duality} to the normalization loss, we use the following numerical criterion.

\begin{lemma}\label{lem:gorenstein-colength}
In the setting of Lemma~\ref{lem:intrinsic-loss}, write $\mathfrak c=t^cB$ for the conductor of $A$ in $B$.
Then
\begin{equation}\label{eq:gorenstein-colength}
 A\ \text{is Gorenstein over}\ R
 \quad\Longleftrightarrow\quad
 2\dim_k(B/A)=dc.
\end{equation}
\end{lemma}
\begin{proof}
The case $A=B$ is immediate, so assume $A\ne B$.
Since $A$ is finite free over the discrete valuation ring $R$, its canonical module is $\operatorname{Hom}_R(A,R)$, so $A$ is Gorenstein over $R$ exactly when it is Gorenstein as a ring.
Since $\dim_k(B/\mathfrak c)=dc$, the numerical condition is equivalent to $\dim_k(A/\mathfrak c)=\dim_k(B/A)$.
The forward implication follows from the conductor length formula of Fanelli--Schr\"oer~\cite[Proposition~A.2]{FS}.
For the converse, apply~\cite[Proposition~A.3]{FS} with $W=k$.
Indeed, $B$ is a discrete valuation ring, $\mathfrak c$ is invertible over $B$, and $A/\mathfrak c$ and $B/A$ have the same dimension over $k$.
\end{proof}


\begin{theorem}\label{thm:normalization-symmetry}
In the setting of Lemma~\ref{lem:intrinsic-loss}, assume $2\dim_k(B/A)=dc$, where $c$ is the conductor exponent.
Put $n=qd$, $m=\lceil c/q\rceil$ and let $a_0\le\cdots\le a_{n-1}$ be the Smith exponents of $A\hookrightarrow B$.
Write $\Xi_{B/A}^{(q)}(z)=\Xi_{B/A}(qz)$ for the centered weighted rank with respect to $v_B$.
\begin{enumerate}
\item The Smith exponents satisfy
\[
 a_j+a_{n-1-j}\in\{m-1,m\}\qquad(0\le j<n).
\]
Exactly $d(qm-c)$ indices give the value $m-1$.
\item We have $2(\Xi_{B/A}^{(q)})'(0)=qm-c$ and
\[
 \Xi_{B/A}^{(q)}(z)=\Xi_{B/A}^{(q)}(-z)\ \text{for all }z\in\mathbb C
 \quad\Longleftrightarrow\quad q\mid c.
\]
If $0<c\le q$, the zeros of $\Xi_{B/A}^{(q)}$ are precisely
\[
 -\frac1q\log\frac{2q-c}{c}+\frac{(2k+1)\pi\mathrm i}{q},
 \qquad k\in\mathbb Z.
\]
\item We have
\[
 \bigl(\LL_{B/A}^{(q)}\bigr)'(0)=\frac c2.
\]
The functional equation
\[
 \LL_{B/A}^{(q)}(\lambda)-\LL_{B/A}^{(q)}(-\lambda)=qm\lambda
\]
holds for every $\lambda\in\mathbb R$ if and only if $q\mid c$, or equivalently, if and only if
\[
 \bigl(\LL_{B/A}^{(q)}\bigr)^{(2r+1)}(0)=0\qquad(r\ge1).
\]
\end{enumerate}
\end{theorem}
\begin{proof}
By~\eqref{eq:gorenstein-colength}, $A$ is Gorenstein over $R$.
The uniformizer of $R$ is $t^q$, so the least integer $j$ with $t^{qj}B\subseteq A$ is $m=\lceil c/q\rceil$.
Since $c\le qm<c+q$, we have
\[
 t^q\mathfrak c\subseteq t^{qm}B\subseteq\mathfrak c,\qquad
 \operatorname{length}_R(\mathfrak c/t^{qm}B)=d(qm-c).
\]
Thus~\eqref{eq:conductor-duality} gives part~\textup{(1)}, and $\mathfrak c=t^{qm}B$ precisely when $q\mid c$.
Rescaling by $q$ in Theorem~\ref{thm:conductor-duality} gives the functional equations and the criterion for vanishing of the higher odd derivatives.
In particular $2(\Xi_{B/A}^{(q)})'(0)=q\,d(qm-c)/n=qm-c$, and~\eqref{eq:normalization-colength} gives $\bigl(\LL_{B/A}^{(q)}\bigr)'(0)=c/2$.

If $0<c\le q$, then $t^qB\subseteq A$, so the exponents are zeros and ones, with exactly $dc/2$ ones.
Hence
\[
 \Xi_{B/A}^{(q)}(z)=e^{qz/2}\left(1-\frac{c}{2q}+\frac{c}{2q}e^{-qz}\right),
\]
which gives the stated zeros.
\end{proof}

Let $\nu\colon V\to W$ be the normalization of an integral curve over $k$.
At a closed point $P\in V$ with $\nu^{-1}(\nu(P))=\{P\}$, completion gives an inclusion
\[
 A=\widehat{\OO}_{W,\nu(P)}\subseteq B=\widehat{\OO}_{V,P}
\]
with finite-length cokernel.
If $B^q\subseteq A$, we write $\LL_{\nu,P}^{(q)}=\LL_{B/A}^{(q)}$ for the local normalization loss at $P$.

Write $\chi_k(C)=\chi_k(C,\OO_C)$ for the Euler characteristic of a proper curve over $k$.
The following proposition describes the contributions of reduction and normalization to the change in Euler characteristic after base change.

\begin{proposition}\label{prop:constant-normalization}
Let $C$ be a regular projective integral curve over a field $k$ of characteristic $p>0$.
Fix a power $q$ of $p$ and a field extension $k'/k$ such that $(k')^q\subseteq k$.
Let $\mathcal N$ be the nilradical of $\OO_{C_{k'}}$, put $W=(C_{k'})_{\mathrm{red}}$ and let $\nu\colon V\to W$ be the normalization.
Then the local normalization loss $\LL_{\nu,P}^{(q)}$ over $k'$ is defined at every closed point $P$ of $V$, and
\begin{equation}\label{eq:constant-normalization}
 \chi_{k'}(V)-\chi_k(C)
 =\sum_{P\in V_{\mathrm{cl}}}[\kappa(P):k']\,(\LL_{\nu,P}^{(q)})'(0)
 -\chi_{k'}(C_{k'},\mathcal N),
\end{equation}
where $P$ runs over the closed points of $V$.
\end{proposition}
\begin{proof}
On a nonempty affine open of $C$ with coordinate ring $S$, put $R=(S\otimes_k k')_{\mathrm{red}}$.
The map $S\to R$ is injective since $S$ is reduced and $S\to S\otimes_k k'$ is faithfully flat.
As $(k')^q\subseteq k$, we have $R^q\subseteq S$.
Thus $R$ is a domain, since the $q$th powers of nonzero elements of $R$ are nonzero in $S$.
In particular $W$ is integral, as these affine opens of $W$ have pairwise nonempty intersections.

Let $T$ be the integral closure of $R$ in its fraction field.
For $b\in T$, we have $b^q\in\operatorname{Frac}(S)$.
Since $R$ is integral over $S$, the element $b^q$ is integral over $S$ and hence belongs to $S$ by normality.
In particular $T^q\subseteq R$.
Each prime of $R$ has a unique prime above it in $T$, since membership of $b$ in a prime of $T$ is determined by membership of $b^q$ in its contraction.
The inclusion $T^q\subseteq R$ persists under localization and completion, so $B^q\subseteq A$ for the completed local rings at $P$ and $\nu(P)$.

For the closed immersion $i\colon W\hookrightarrow C_{k'}$, the exact sequence
\[
 0\longrightarrow\mathcal N\longrightarrow\OO_{C_{k'}}
 \longrightarrow i_*\OO_W\longrightarrow0
\]
gives $\chi_{k'}(W)=\chi_k(C)-\chi_{k'}(C_{k'},\mathcal N)$, since cohomology commutes with extension of the ground field.
The normalization sequence
\[
 0\longrightarrow\OO_W\longrightarrow\nu_*\OO_V
 \longrightarrow\mathcal Q\longrightarrow0
\]
has cokernel supported at finitely many points, with completed stalk $B/A$ at $\nu(P)$.
Since $\nu$ is finite,~\eqref{eq:normalization-colength} over $k'$ gives
\[
 \chi_{k'}(V)-\chi_{k'}(W)=\dim_{k'} H^0(W,\mathcal Q)
 =\sum_{P\in V_{\mathrm{cl}}}[\kappa(P):k']\,(\LL_{\nu,P}^{(q)})'(0),
\]
where $P$ runs over the closed points of $V$.
Substituting the expression for $\chi_{k'}(W)$ proves~\eqref{eq:constant-normalization}.
\end{proof}

If $C$ is geometrically integral, then $\mathcal N=0$ and $V$ has constant field $k'$.
In this case the left side of~\eqref{eq:constant-normalization} is the genus drop $g(C)-g(V)$.

\section{Riemann--Hurwitz and genus change}\label{sec:rh}
\subsection{Proof of Theorem~\ref{thm:rh}}\label{subsec:initial-slope}
Retain the factorization $X\xrightarrow{\pi}Z\xrightarrow{h}Y$ of Theorem~\ref{thm:rh}, with $\deg\pi=q$ and $\deg h=n_s$.
The intermediate curve $Z$ is regular and projective.

Fix a closed point $P$ of $Z$ and put $Q=h(P)$.
Write $E_P=\operatorname{Frac}\widehat{\OO}_{Z,P}$ and $F_Q=\operatorname{Frac}\widehat{\OO}_{Y,Q}$.
Since $h$ is finite, completion at $Q$ gives
\[
 \widehat{(h_*\OO_Z)_Q}\simeq\prod_{P'\mid Q}\widehat{\OO}_{Z,P'}.
\]
On passing to fraction fields we obtain $k(Z)\otimes_{k(Y)}F_Q\simeq\prod_{P'\mid Q}E_{P'}$.
Thus $E_P/F_Q$ is finite separable since $k(Z)/k(Y)$ is separable.

Choose a finite Galois extension $L_P/F_Q$ containing $E_P$ and put $R_P=\OO_{L_P}$.
Write $v_P$ for the normalized valuation of $E_P$ and its unique extension to $L_P$.
Let $D_P=D_{E_P/F_Q}$ be the Dedekind embedding over $R_P$.
Since $v_P$ assigns a uniformizer of $R_P$ the value $1/e(L_P/E_P)$, the separable loss is
\begin{equation}\label{eq:local-loss}
 \LL_P^{\mathrm{sep}}(\lambda)=\LL_{D_P,v_P}(\lambda)
 =\LL_{E_P/F_Q}\left(\frac{\lambda}{e(L_P/E_P)}\right).
\end{equation}
Enlarging $L_P$ extends $D_P$ by scalars, since all the embeddings of $E_P$ already take values in $L_P$.
Since Smith bases extend under scalar extension and the extended valuation $v_P$ preserves the valuations of the diagonal entries, the loss $\LL_{D_P,v_P}$ is unchanged.
Any two choices of $L_P$ therefore give the same loss, since both embed into a common finite Galois extension of $F_Q$.

If $q=1$, then $Z=X$ and we take $N_P=\operatorname{id}_{R_P}$, so $\LL_P^{\mathrm{ins}}=\LL_{N_P,v_P}=0$.
For $q>1$, write $q=p^e$ with $p=\operatorname{char} k$.
The inseparable loss comes from the normalization of the Frobenius twist.

If $q>1$ and $X$ is geometrically integral, then $Z$ is the normalization of $X^{(q)}=X\times_{k,F_k^e}k$, where $F_k$ is the Frobenius of $k$.
The normalization map $\nu\colon Z\to X^{(q)}$ makes the following diagram commute, where $F^{(q)}_{X/k}$ denotes the relative $q$-power Frobenius.
\begin{equation}\label{eq:twist-diagram}
\begin{tikzpicture}[baseline=(current bounding box.center),>=stealth]
 \node (X) at (0,1.55) {$X$};
 \node (Y) at (-2.8,0) {$Y$};
 \node (Z) at (0,0) {$Z$};
 \node (T) at (2.8,0) {$X^{(q)}$};
 \draw[->] (X) -- node[above left] {$f$} (Y);
 \draw[->] (X) -- node[right] {$\pi$} (Z);
 \draw[->] (X) -- node[above right] {$F^{(q)}_{X/k}$} (T);
 \draw[->] (Z) -- node[below] {$h$} (Y);
 \draw[->] (Z) -- node[below] {$\nu$} (T);
\end{tikzpicture}
\end{equation}

For $q>1$, apply Proposition~\ref{prop:constant-normalization} to the extension $k^{1/q}/k$ and identify $k^{1/q}$ with $k$ by taking $q$th powers.
Then $P$ is the unique point of $Z$ above $\nu(P)$, and the completed local rings
\[
 A_P=\widehat{\OO}_{X^{(q)},\nu(P)}\subseteq B_P=\widehat{\OO}_{Z,P}
\]
satisfy $B_P^q\subseteq A_P$.
Choose a uniformizer $t$ of $B_P=\OO_{E_P}$.
Since $k[[t^q]]\subseteq A_P\subseteq B_P\subseteq R_P$, we may extend the inclusion $\varphi_P\colon A_P\hookrightarrow B_P$ to $R_P$ by setting
\begin{equation}\label{eq:local-normalization-map}
 N_P=\operatorname{id}_{R_P}\otimes_{k[[t^q]]}\varphi_P\colon
 R_P\otimes_{k[[t^q]]}A_P\longrightarrow R_P\otimes_{k[[t^q]]}B_P.
\end{equation}
The map $N_P$ is injective since $R_P$ is torsion-free and hence flat over $k[[t^q]]$.
Each Smith exponent $a_j$ of $\varphi_P$ becomes $q e(L_P/E_P)a_j$ over $R_P$, since $v_P(t^q)=q$.
Measuring the diagonal entries with $v_P$ therefore gives
\begin{equation}\label{eq:local-inseparable-loss}
 \LL_P^{\mathrm{ins}}(\lambda)=\LL_{N_P,v_P}(\lambda)
 =\LL_{\varphi_P}(q\lambda)=\LL_{\nu,P}^{(q)}(\lambda).
\end{equation}
This formula and Lemma~\ref{lem:intrinsic-loss} give independence of $L_P$ and $t$, as well as the identity
\begin{equation}\label{eq:local-inseparable-slope}
 [\kappa(P):k]\,(\LL_P^{\mathrm{ins}})'(0)=\dim_k(B_P/A_P).
\end{equation}

Both $D_P$ and $N_P$ are inclusions of finite free $R_P$-modules that become isomorphisms over $L_P$.
Their tensor product $\Phi_P=D_P\otimes_{R_P}N_P$ is therefore an inclusion of lattices.
Applying Proposition~\ref{prop:loss}\,\textup{(3)} with the same valuation $v_P$ on both factors gives
\begin{equation}\label{eq:tensor-loss}
 \LL_{\Phi_P,v_P}(\lambda)
 =\underbrace{\LL_{D_P,v_P}(\lambda)}_{\LL_P^{\mathrm{sep}}(\lambda)}
 +\underbrace{\LL_{N_P,v_P}(\lambda)}_{\LL_P^{\mathrm{ins}}(\lambda)}.
\end{equation}
In particular, the loss of $\Phi_P$ is independent of all choices.
For $h$ alone the second factor is the identity, and for $\pi$ alone the Dedekind embedding is an isomorphism.

\begin{proof}[Proof of Theorem~\ref{thm:rh}]
Fix a closed point $P$ of $Z$ and put $Q=h(P)$.
By Theorem~\ref{thm:weighted-rank}\,\textup{(3)} and the chain rule,
\begin{equation}\label{eq:local-different}
 2(\LL_P^{\mathrm{sep}})'(0)=d_{E_P/F_Q}=:d_P.
\end{equation}

Put $\mathcal B=h_*\OO_Z$, a vector bundle of rank $n_s$ on $Y$.
By separability the trace pairing induces an injection $\mathcal B\hookrightarrow\mathcal B^\vee$ with cokernel of finite support.
After completion at $Q$, the cokernel is $\bigoplus_{P\mid Q}\DD_{E_P/F_Q}^{-1}/\OO_{E_P}$ by the definition of the different.
Each summand has $\OO_{E_P}$-length $d_P$, so~\eqref{eq:local-different} gives
\[
 2\LL_h'(0)=\sum_{P\in Z_{\mathrm{cl}}}[\kappa(P):k]d_P
 =\chi_k(Y,\mathcal B^\vee)-\chi_k(Y,\mathcal B),
\]
where $P$ runs over the closed points of $Z$.
Since $\chi_k(Y,\mathcal B)=\chi_k(Z)$ and the degrees of $\mathcal B$ and $\mathcal B^\vee$ cancel, Riemann--Roch gives
\[
 \LL_h'(0)=n_s\chi_k(Y)-\chi_k(Z).
\]

For $q>1$, the curve $X_{k^{1/q}}$ is integral, so the nilradical term in~\eqref{eq:constant-normalization} vanishes.
Under the isomorphism $k^{1/q}\to k$ given by $q$th powers, the normalization map of $X_{k^{1/q}}$ identifies with $\nu\colon Z\to X^{(q)}$ in diagram~\eqref{eq:twist-diagram}.
This identification preserves Euler characteristics, residue degrees and Smith exponents.
Thus
\[
 \LL_\pi'(0)=\sum_{P\in Z_{\mathrm{cl}}}[\kappa(P):k]\,(\LL_P^{\mathrm{ins}})'(0)
 =\chi_k(Z)-\chi_k(X),
\]
where $P$ runs over the closed points of $Z$.
For $q=1$ this identity holds because $Z=X$ and $\LL_\pi=0$.

All local Smith exponents are nonnegative, so a local loss with zero initial slope vanishes identically.
The trace cokernel and the normalization quotient have finite support.
Hence the sum in~\eqref{eq:global-loss} is finite, and summing~\eqref{eq:tensor-loss} over the closed points $P$ of $Z$ gives
\begin{equation}\label{eq:loss-decomposition}
 \LL_f(\lambda)=
 \underbrace{\sum_{P\in Z_{\mathrm{cl}}}[\kappa(P):k]\,\LL_P^{\mathrm{sep}}(\lambda)}_{\LL_h(\lambda)}
 +
 \underbrace{\sum_{P\in Z_{\mathrm{cl}}}[\kappa(P):k]\,\LL_P^{\mathrm{ins}}(\lambda)}_{\LL_\pi(\lambda)}.
\end{equation}
Differentiating at zero and adding the two slope formulas cancels $\chi_k(Z)$ and proves~\eqref{eq:riemann-hurwitz-loss}.
\end{proof}

\subsection{Finite-distance bounds and separation}\label{subsec:finite-distance}
Let $f\colon X\to Y$ be as in Theorem~\ref{thm:rh}.
For each local map $\Phi_P\colon U_P\to V_P$ in~\eqref{eq:global-loss}, place $U_P^\vee$ and $V_P$ at distance $d>0$.
Summing the local scaling law of \S\ref{subsec:weighted-rank} with the residue degree weights gives
\[
 \LL_{f,d}(\lambda)
 :=\sum_{P\in Z_{\mathrm{cl}}}[\kappa(P):k]\,\LL_{\Phi_P,v_P,d}(\lambda)
 =d\LL_f(\lambda/d).
\]
Theorem~\ref{thm:rh} uses unit distance, so $\LL_{f,1}=\LL_f$.
\begin{center}
\begin{tikzpicture}[font=\small,>=stealth]
  \foreach \x in {0,1.7}{
    \draw[gray!65,thin,densely dashed] (\x,2) -- (\x,.45);
  }
  \node[anchor=east] at (-.48,2) {$\LL_f(1)$};
  \node[anchor=east] at (-.48,.45) {$\LL_{f,d}(1)$};
  \foreach \y/\x/\pos in {2/1.7/1,.45/4/d}{
    \draw[brown,semithick] (0,\y) -- (\x,\y);
    \fill[ink] (0,\y) circle (2.3pt);
    \fill[brown] (\x,\y) circle (2.3pt);
    \node[above=4pt,fill=white,inner sep=1pt] at (0,\y) {$U_P^\vee$};
    \node[above=4pt,inner sep=1pt] at (\x,\y) {$V_P$};
    \node[below=4pt,fill=white,inner sep=1pt] at (0,\y) {$0$};
    \node[below=4pt,fill=white,inner sep=1pt] at (\x,\y) {$\pos$};
  }
  \draw[brown!65,fill=white,thin] (1.7,.45) circle (1.6pt);
  \node[below=4pt,inner sep=1pt,text=brown!75] at (1.7,.45) {$1$};
  \draw[brown,semithick,densely dotted,->] (4.15,.45) -- (5,.45)
    node[right,inner sep=2pt] {$\infty$};
  \begin{scope}[shift={(6.45,.15)}]
    \pgfmathsetmacro{\cutx}{2.25}
    \pgfmathsetmacro{\cuty}{2.2*ln(2/(1+exp(-1.12*\cutx)))}
    \draw[gray!85,->] (0,0) -- (5.35,0) node[right,text=brown] {$\lambda$};
    \draw[gray!85,->] (0,0) -- (0,2.55);
    \draw[gray!70,densely dotted] (\cutx,0) -- (\cutx,\cuty);
    \draw[ink,semithick] (0,0) -- (1.85,{1.85*2.2*1.12/2})
      node[right] {tangent};
    \draw[brown,dashed,semithick] (0,0) -- (3.95,{3.95*\cuty/\cutx})
      node[right] {secant};
    \draw[ink,thick,domain=0:4.65,samples=65]
      plot (\x,{2.2*ln(2/(1+exp(-1.12*\x)))}) node[right] {$\LL_f(\lambda)$};
    \fill[ink] (0,0) circle (1.8pt) node[below left] {$0$};
    \fill[brown] (\cutx,\cuty) circle (2.3pt);
    \node[below=2pt] at (\cutx,0) {$1/d$};
    \draw[brown,thin,->] (1.82,-.29) -- (.18,-.29);
  \end{scope}
\end{tikzpicture}
\end{center}
Since $\LL_f(0)=0$, the loss at $\lambda=1$ is the slope of the secant from $0$ to $1/d$ on the graph of $\LL_f$,
\[
 M_f(d):=\LL_{f,d}(1)
 =d\LL_f(1/d)
 =\frac{\LL_f(1/d)-\LL_f(0)}{1/d}
 \xrightarrow[d\to\infty]{} \LL_f'(0)=:C_f.
\]
How rapidly does $M_f(d)$ approach the Riemann--Hurwitz correction $C_f$?
\par

Suppose now that $f$ is separable.
Write $w_P=[\kappa(P):k]$ and let $e_P$ and $d_P$ be the ramification index and different exponent at $P\in X_{\mathrm{cl}}$.
Then $C_f=\frac12\sum_P w_Pd_P$.
At each $P$ let $\xi_P$ be a uniformly sampled entry of the Smith list of the Dedekind embedding $D_P$, measured with $v_P$ as in~\eqref{eq:local-loss}.

\begin{theorem}\label{thm:finite-distance}
Suppose that the residue extensions of $f$ are separable.
For every $d>0$ we have
\begin{equation}\label{eq:finite-distance}
 C_f-d\log\cosh\frac{C_f}{d}
 \le M_f(d)\le
 C_f-2C_fd\log\cosh\frac{1}{2d}.
\end{equation}
If $C_f>0$, equality on the left holds exactly when there is a single ramified closed point, rational over $k$ and of index two.
Equality on the right holds exactly when every ramified point is tame of index two.
The lower bound holds even for inseparable residue extensions.
\end{theorem}
\begin{proof}
Put $x=1/(2d)$.
By Theorem~\ref{thm:weighted-rank}\,\textup{(1)}, the list is symmetric about $d_P/2$.
Its minimum is zero since $D_P$ preserves the unit.
Centering each local sum in~\eqref{eq:loss-decomposition} therefore gives
\[
 C_f-M_f(d)=d\sum_P w_P\log Z_P(x),\qquad
 Z_P(x)=\mathbb E\cosh\bigl((d_P-2\xi_P)x\bigr).
\]
In particular $Z_P(x)\le\cosh(d_Px)$, with equality exactly when the list is supported on its endpoints.
Since $\cosh(u+v)>\cosh u\cosh v$ for $u,v>0$, summing with the integer weights $w_P$ gives
$C_f-M_f(d)\le d\log\cosh(2C_fx)$.
If $C_f>0$, equality requires a single point with $d_P>0$, of weight one, and equality in its local bound.

Now assume the residue extensions are separable and fix a ramified point $P$.
Write $m=e_P$ and $D=d_P$.
By~\eqref{eq:unramified-blocks} we may compute $Z_P$ on a totally ramified block of size $m$.
Its reduction has rank one since all embeddings induce the same residue map.
Thus each endpoint has probability $1/m$, which proves the equality criterion on the left.
Also $D\ge m-1$, with equality precisely in the tame case.
Indeed, for the totally ramified extension, a uniformizer $\theta$ generates the ring of integers and the different is generated by $F'(\theta)$ for the Eisenstein polynomial $F$ of $\theta$~\cite[Chapter~III]{Serre}.
The leading term has valuation $m-1$ in the tame case and higher valuation otherwise, while all other terms have valuation at least $m$.

For the upper bound on $M_f(d)$, retaining the excess over one at the two endpoints gives
\[
 Z_P(x)\ge 1+\frac{2}{m}\bigl(\cosh(Dx)-1\bigr).
\]
Let $S$ be the sum of $D$ independent random signs, each equally likely to be $1$ or $-1$.
Since $\mathbb E S^2=D$ and $|S|\le D$, we have $\mathbb E S^{2j}\le D^{2j-1}$ for every $j\ge1$.
Expanding the hyperbolic cosine and using $m\le D+1\le2D$ gives
\[
 (\cosh x)^D=\mathbb E\cosh(Sx)
 \le 1+\frac{\cosh(Dx)-1}{D}\le Z_P(x).
\]
The last inequality is strict unless $m=2D$, which forces $D=1$ and $m=2$.
Conversely, in that case $Z_P(x)=\cosh x$.
Taking logarithms and summing proves the upper bound and its equality criterion.
\end{proof}

If the residue extensions of $f$ are separable, expanding~\eqref{eq:finite-distance} to first order in $1/d$ gives
\[
 \frac{C_f}{2}\le \sum_P w_P\var(\xi_P)=-\LL_f''(0)\le C_f^2.
\]
The identity follows by differentiating each local loss $-\log\mathbb E(e^{-\lambda\xi_P})$ twice at zero.

\begin{example}[Reduction modulo two]\label{ex:distance-reduction}
For the maps $f(t)=t^3$ and $g(t)=t^2+1/t$ of $\mathbb P^1$ over $\mathbb Z_{(2)}$, both geometric fibres have $C_f=C_g=2$.
For every $d>0$, we have $M_f(d)<M_g(d)$ in characteristic zero and $M_f(d)>M_g(d)$ in characteristic two.
Indeed, $f$ remains tame of index three at zero and infinity, so $M_f(d)$ lies strictly between the bounds in~\eqref{eq:finite-distance}.
Since $g'(t)=(2t^3-1)/t^2$, the three simple critical points of $g$ in the affine line coalesce with its double pole at infinity modulo two.
Thus $g$ attains the upper bound before reduction (four tame points of index two) and the lower bound afterwards (one wild point of index two and different exponent four).
\end{example}

Let $\pi_e\colon X\to Z_e$ be the normalized Frobenius of degree $q=p^e>1$ on a regular projective geometrically integral curve over a field $k$ of characteristic $p>0$.

\begin{theorem}\label{thm:separation}
Let $h$ be any finite separable cover of regular projective integral curves over $k$ with $\LL_h'(0)=\LL_{\pi_e}'(0)=\Delta_e=C>0$.
Suppose $q>2C$.
Then for every $d>0$ we have
\[
 M_{\pi_e}(d)<C-d\log\cosh(C/d)\le M_h(d).
\]
The second derivatives satisfy
\[
 -\LL_h''(0)\le C^2<C(q-C)\le -\LL_{\pi_e}''(0).
\]
\end{theorem}
\begin{proof}
The lower bound for $M_h(d)$ in Theorem~\ref{thm:finite-distance} holds without any restriction on the residue extensions.
Thus
\[
 -\LL_h''(0)=\lim_{d\to\infty}2d(C-M_h(d))
 \le\lim_{d\to\infty}2d^2\log\cosh(C/d)=C^2.
\]

By~\eqref{eq:local-inseparable-loss}, the Smith exponents of $N_P$ measured with $v_P$ are nonnegative multiples of $q$.
At each contributing point $P$ of $Z_e$, draw $[\kappa(P):k]$ entries uniformly with replacement from this list.
Make all draws independently and let $S$ be their sum.
Multiplying the normalized weighted ranks in~\eqref{eq:loss-decomposition} gives
\[
 e^{-\LL_{\pi_e}(\lambda)}=\mathbb E e^{-\lambda S},\qquad
 \mathbb E S=C,\qquad \var(S)=-\LL_{\pi_e}''(0).
\]
Since $S$ is either zero or at least $q$, we have $S^2\ge qS$ and hence $\var(S)\ge C(q-C)>C^2$.

For $s>0$ the function $(1-e^{-s/d})/s=\int_0^{1/d}e^{-su}\,du$ is strictly decreasing.
Applying this first to the positive values of $S$ and then to $q>2C$ gives
\[
 e^{-M_{\pi_e}(d)/d}=\mathbb E e^{-S/d}
 \ge 1-\frac Cq(1-e^{-q/d})
 >\frac{1+e^{-2C/d}}2
 =e^{-C/d}\cosh(C/d).
\]
Taking logarithms yields the strict upper bound for $M_{\pi_e}(d)$.
\end{proof}
\par

\subsection{Recovering the geometric genus drop from two derivatives}\label{subsec:mixed}
Let $f=h\circ\pi_e$ be a finite cover of regular projective integral curves over a field $k$ of characteristic $p>0$, with geometrically integral source $X$ and inseparable degree $q=p^e>1$.
Write $C=\LL_f'(0)$, $V=-\LL_f''(0)$ and $b=(p-1)/\gcd(2,p-1)$.
We use $V$ to separate the two contributions to $C=\LL_h'(0)+\Delta_e$ without any restriction on the ramification or residue extensions of $h$.

\begin{theorem}\label{thm:mixed}
Suppose $q>2C$.
For each $u\in b\mathbb Z\cap[0,C]$, put
\[
 I_u=\bigl[u(q-u),\,(q-b)u+(C-u)^2\bigr].
\]
Then $\Delta_e=\Delta=g_X-g(\widetilde X)\in b\mathbb Z\cap[0,C]$ and $V\in I_\Delta$.
If $bq>C^2+b^2$, the intervals $I_u$ are pairwise disjoint and
\[
 \Delta=\max\{u\in b\mathbb Z\cap[0,C]\mid u(q-u)\le V\}.
\]
In particular, if $q>C^2+1$, then $C$, $V$ and $q$ determine the geometric genus drop $\Delta_e=\Delta$.
\end{theorem}
\begin{proof}
Since $\pi_e$ factors through $\pi_1$, Theorem~\ref{thm:rh} gives $\Delta_1\le\Delta_e\le C<q$.
Hence $Z_e$ is smooth by~\cite[Corollary~2.7(v)]{HS}.
Thus $\Delta_e=\Delta=\sum_i\delta_i$ and $2\delta_{\max}\le2\Delta\le2C<q$.
Each $\delta_i$ is a positive multiple of $b$ by~\cite[Remark~2.21(iii)]{HS}, so $\Delta\in b\mathbb Z\cap[0,C]$.

Let $P\in Z_e$ lie above a singularity of $X^{(q)}$ and put $w_P=[\kappa(P):k]$.
Since $2\delta_{\max}<q$, the extension $\kappa(P)/k$ is separable by~\cite[Theorem~1.1(i) and Remark~2.21(ii)]{HS}.
The normalization map is universally injective by the $q$th power inclusion in the proof of Proposition~\ref{prop:constant-normalization}.
Thus over $\bar k$ the quotient $B_P/A_P$ splits into $w_P$ conjugate summands of common dimension $\delta_i$, one for each geometric singularity above the image of $P$.
The conductor exponent is therefore $2\delta_i$ by~\cite[Theorem~1.1(b)]{Stohr}.
For a uniformizer $s$ of $B_P$, we have $s^qB_P\subseteq A_P$ since $2\delta_i<q$.
Hence the $qw_P$ Smith exponents over $k[[s^q]]$ are zeros and ones, with exactly $w_P\delta_i$ ones by Lemma~\ref{lem:intrinsic-loss}.
After rescaling by $q$, a uniformly chosen entry equals $q$ with probability $\delta_i/q$ and zero otherwise.
Its variance is $\delta_i(q-\delta_i)$.
The weight $w_P$ counts each geometric singularity once, so Proposition~\ref{prop:loss}\,\textup{(2)} and~\eqref{eq:loss-decomposition} give
\begin{equation}\label{eq:mixed-variance}
 V=-\LL_h''(0)+q\Delta-\sum_i\delta_i^2.
\end{equation}
Since each $\delta_i\ge b$ and $\sum_i\delta_i=\Delta$, we have $b\Delta\le\sum_i\delta_i^2\le\Delta^2$.
The separable contribution $-\LL_h''(0)$ is a weighted sum of variances.
As in the proof of Theorem~\ref{thm:separation}, the lower bound in Theorem~\ref{thm:finite-distance} gives $-\LL_h''(0)\le\LL_h'(0)^2=(C-\Delta)^2$.
Combining these inequalities gives $V\in I_\Delta$.

For $u,u+b\in b\mathbb Z\cap[0,C]$, we have
\[
 \min I_{u+b}-\max I_u
 =bq-C^2-b^2+u(2C-b-2u).
\]
Since $u+b\le C$, we have $2C-b-2u\ge b$.
Thus if $bq>C^2+b^2$, each interval lies strictly to the left of the next.
As $V\in I_\Delta$, the largest $u\in b\mathbb Z\cap[0,C]$ with $\min I_u\le V$ is precisely $\Delta$.

Finally, $q>C^2+1$ implies $q>2C$.
If $C<b$, then $b\mathbb Z\cap[0,C]=\{0\}$.
Otherwise $bq>b(C^2+1)\ge C^2+b^2$, so the recovery formula applies.
\end{proof}

The leading coefficient in the bound $q>C^2+1$ is optimal even when the separable degree and arithmetic genus are known.

\begin{theorem}\label{thm:mixed-sharp}
For every $n=2^r\ge8$ and $q=n^2$, there are two covers of the same projective line in characteristic two with separable degree two and inseparable degree $q$.
Their sources are regular projective geometrically integral curves of arithmetic genus $n+1$.
Both satisfy
\[
 C=n+2,\qquad V=n^3-2n,
\]
but their geometric genera are zero and one.
In particular, $q<C^2$ and $\displaystyle\lim_{r\to\infty}\frac{q}{C^2}=1$.
\end{theorem}
\begin{proof}
Work over $k=\overline{\mathbb F}_2(a)$ with $a$ transcendental.
Let $E$ be the smooth plane cubic $z^2+z=x^3$ and take the separable double covers
\[
 h_0\colon\mathbb P^1\to\mathbb P^1,\quad z\mapsto z^2+z,\qquad
 h_1\colon E\to\mathbb P^1,\quad (x,z)\mapsto x.
\]
Each is \'etale over the affine line and totally ramified at the unique rational point above infinity.
Riemann--Hurwitz gives $\LL_{h_0}'(0)=1$ and $\LL_{h_1}'(0)=2$.
Both attain the lower bound in Theorem~\ref{thm:finite-distance}, so $-\LL_{h_j}''(0)=\LL_{h_j}'(0)^2$ for $j=0,1$.

For $X_0$ take the regular projective model of $y^2=a+x^{2n+3}$.
The ideal $(x)$ is maximal since $a$ is nonsquare, and the odd pole order gives a smooth point at infinity.
Over $k^{1/2}$ the parametrization $x=z^2$, $y=\sqrt a+z^{2n+3}$ gives a rational curve with one cusp of delta invariant $n+1$.

For $X_1$ take the regular projective model over $E$ of
\[
 y^2=a+xQ(x)^2,
\]
where $Q\in\overline{\mathbb F}_2[x]$ has one triple root, one simple root and $n/4-2$ double roots, with no other roots.
Both $X_0$ and $X_1$ are geometrically integral since the respective right hand sides have nonzero differential over $\bar k$.
For each root $c$ of multiplicity $m$, the two points of $E$ above $c$ have parameter $x-c$, which still generates the maximal ideal upstairs since $a$ is nonsquare.
Over $\bar k$, translating $y$ by $\sqrt a+\sqrt c\,Q(x)$ gives the completed ring $\bar k[[s^2,s^{2m+1}]]$ with $x-c=s^2$, of delta invariant $m$.
All other finite points are smooth by differentiation.
At infinity $x$ and $z$ have pole orders two and three, so
\[
 (y/Q+z/x)^2=a/Q^2+z/x^2
\]
has a simple zero, giving a smooth point upstairs.
Over $k^{1/2}$ the functions $u=(y+\sqrt a)/Q$ and $v=z+u^3$ satisfy $u^2=x$, $v^2=z$ and $v^2+v=u^3$.
They generate the function field, so the normalization is $E$.

Since both normalizations are defined over $\mathbb F_2$, the normalized $q$th twists of $X_0$ and $X_1$ are $\mathbb P^1_k$ and $E$, respectively.
Compose the normalized Frobenius maps with $h_0$ and $h_1$.
For $X_1$ the multiplicities of the roots of $Q$ each occur twice, giving $\sum_i\delta_i=n$ and $\sum_i\delta_i^2=2n+4$.
Thus the two genus drops are $n+1$ and $n$, both arithmetic genera are $n+1$ and both corrections equal $n+2$.
Since $q>2(n+2)$, formula~\eqref{eq:mixed-variance} gives the same variance for both covers,
\[
 1+q(n+1)-(n+1)^2=n^3-2n=4+qn-(2n+4).
 \qedhere
\]
\end{proof}
\par

\section{The genus congruence and its sharpness}\label{sec:limits}
\subsection{Higher odd derivatives and the genus congruence}\label{subsec:genus-mod}
Let $f=h\circ\pi\colon X\to Z\to Y$ be a finite cover of regular projective integral curves over $k$, with $\pi$ purely inseparable of degree $q$ and $h$ separable.
If $q>1$, assume that $X$ is geometrically integral.
By Theorem~\ref{thm:weighted-rank}\,\textup{(3)}, the higher odd derivatives of $\LL_h$ vanish at zero.
Thus differentiating~\eqref{eq:loss-decomposition} gives
\begin{equation}\label{eq:odd-derivatives}
 \LL_f^{(2r+1)}(0)=\LL_\pi^{(2r+1)}(0)
 =\sum_{P\in Z_{\mathrm{cl}}}[\kappa(P):k]\,(\LL_P^{\mathrm{ins}})^{(2r+1)}(0)
 \qquad(r\ge1),
\end{equation}
where $P$ runs over the closed points of $Z$.

Assume now that $q=p^e>1$, where $p=\operatorname{char}k$.
Then $Z$ is the normalization of $X^{(q)}$ and $\pi$ is induced by the relative $q$-power Frobenius.
To indicate the dependence on $e$, we write $Z_e$ for $Z$ and $\pi_e$ for $\pi$.
The genus drop is $\Delta_e=g_X-g_{Z_e}=\LL_{\pi_e}'(0)$.

To recover information about $\Delta_e$ from the higher odd derivatives, put
\[
 H_f(\lambda)=\LL_f'(\lambda)+\LL_f'(-\lambda)-2\LL_f'(0),
 \qquad R_f=\lim_{\lambda\to+\infty}H_f(\lambda).
\]
The function $H_f$ is even and real analytic, with $H_f(0)=0$ and $H_f^{(2r)}(0)=2\LL_f^{(2r+1)}(0)$ for $r\ge1$.
Thus~\eqref{eq:odd-derivatives} gives $H_f=H_{\pi_e}$.

\begin{proposition}\label{prop:conductor-residue}
For $P\in Z_e$ closed, put $w_P=[\kappa(P):k]$ and let $\mathfrak m_{B_P}^{c(P)}$ be the conductor of $A_P\subseteq B_P$.
Then
\begin{equation}\label{eq:conductor-residue}
 R_f=q\sum_{P\in (Z_e)_{\mathrm{cl}}} w_P\left\lceil\frac{c(P)}{q}\right\rceil-2\Delta_e
 =\sum_{P\in (Z_e)_{\mathrm{cl}}} w_P\left(q\left\lceil\frac{c(P)}{q}\right\rceil-c(P)\right).
\end{equation}
In particular $R_f$ is a nonnegative integer, and it vanishes if and only if $q\mid c(P)$ for every $P$.
\end{proposition}
\begin{proof}
The derivative of a local loss is the weighted mean of its scaled Smith exponents.
At $+\infty$ and $-\infty$ it tends to their minimum and maximum, respectively.
The minimum for $A_P\subseteq B_P$ is zero since $1\in A_P$.
For a uniformizer $t$ of $B_P$, the largest Smith exponent over $k[[t^q]]$ is the least $m$ such that $t^{qm}B_P\subseteq A_P$.
Hence the largest scaled exponent is $q\lceil c(P)/q\rceil$.
Since $\LL_{\pi_e}'(0)=\Delta_e$, summing gives the first equality.
St\"ohr's conductor formula~\cite[Theorem~1.1(b)]{Stohr} gives
\begin{equation}\label{eq:conductor-length}
 w_P c(P)=2\dim_k(B_P/A_P).
\end{equation}
The normalization sequence now gives the second equality.
\end{proof}

\begin{proof}[Proof of Theorem~\ref{thm:delta}\,\textup{(1)}]
The higher odd derivatives of $\LL_f$ at zero determine the Taylor series of $H_f$ at zero and hence, by real analyticity, its values on $\mathbb R$.
They therefore determine $R_f=\lim_{\lambda\to+\infty}H_f(\lambda)$.
By~\eqref{eq:conductor-residue}, $2\Delta_e\equiv-R_f\pmod q$.
Tate's theorem~\cite[Corollary~1]{Tate} gives $(p-1)\mid 2\Delta_e$.
Multiplying the congruence by $(q-1)/(p-1)$ and using $q-1\equiv-1\pmod q$ gives
\begin{equation}\label{eq:genus-congruence-proof}
 \frac{2\Delta_e}{p-1}\equiv\frac{q-1}{p-1}R_f\pmod q.
\end{equation}
Thus any two possible values of $\Delta_e$ differ by a multiple of $q(p-1)/2$, including when $p=2$.
Proposition~\ref{prop:sharp-modulus} shows that this difference is attained.
\end{proof}

\subsection{The functional equation for the inseparable factor}
For later use, put $T=e^{-q\lambda}$ and write $e^{-\LL_{\pi_e}(\lambda)}=P(T)$.
The scaled exponents are multiples of $q$, so $P$ is a polynomial with $P(0)>0$ and $P(1)=1$.
Its degree is $\sum_{P'\in (Z_e)_{\mathrm{cl}}}w_{P'}\lceil c(P')/q\rceil$, where $P'$ runs over the closed points of $Z_e$.
Let $P^*(T)=T^{\deg P}P(1/T)$ be its reciprocal polynomial.
To recover $P$ without knowing $q$, put $u=e^{-\lambda}$ and define
\begin{equation}\label{eq:odd-quotient}
 J_f(u)=\exp\bigl(\LL_f(-\lambda)-\LL_f(\lambda)+2\lambda\LL_f'(0)\bigr).
\end{equation}
The linear term cancels, so the odd derivatives of $\LL_f$ at zero starting with the third determine the germ of $J_f$ at $u=1$.
The functional equation for $\LL_h$ gives $J_f=J_{\pi_e}$.
Since $\LL_{\pi_e}'(0)=\Delta_e$ and $R_f=q\deg P-2\Delta_e$, we obtain
\begin{equation}\label{eq:odd-rational}
 J_f(u)=u^{-2\Delta_e}\frac{P(u^q)}{P(u^{-q})}
       =u^{R_f}\frac{P(u^q)}{P^*(u^q)}.
\end{equation}
Thus $J_f$ is rational and its germ determines it uniquely.
Both $P$ and $P^*$ are nonzero at zero, so $\operatorname{ord}_{u=0}J_f=R_f$.
Logarithmic differentiation gives $uJ_f'(u)/J_f(u)=H_f(\lambda)$ and hence
\begin{equation}\label{eq:reciprocal-loss}
 R_f-H_f(\lambda)=qT\left(\frac{(P^*)'}{P^*}-\frac{P'}P\right)(T).
\end{equation}

Put $N=\deg P$ and define the centered weighted rank of $\pi_e$ by
\[
 \Xi_{\pi_e}(z)=e^{qNz/2}P(e^{-qz}),\qquad z\in\mathbb C.
\]
The following result is the global counterpart of Theorem~\ref{thm:normalization-symmetry}.

\begin{theorem}\label{thm:inseparable-symmetry}
For the factorization $f=h\circ\pi_e$ above, we have $2\Xi_{\pi_e}'(0)=R_f$ and
\[
 \Xi_{\pi_e}\ \text{is even}
 \quad\Longleftrightarrow\quad R_f=0
 \quad\Longleftrightarrow\quad q\mid c(P')\ \text{for every closed }P'\in Z_e.
\]
These conditions are also equivalent to each of the following.
\begin{enumerate}
\item $\LL_{\pi_e}(\lambda)-\LL_{\pi_e}(-\lambda)=2\Delta_e\lambda$ for every $\lambda\in\mathbb R$.
\item $\LL_f^{(2r+1)}(0)=0$ for every $r\ge1$.
\end{enumerate}
\end{theorem}
\begin{proof}
Since $P(1)=1$ and $\LL_{\pi_e}'(0)=\Delta_e$, differentiation gives
$2\Xi_{\pi_e}'(0)=qN-2\Delta_e=R_f$.
Thus evenness implies $R_f=0$, which is equivalent to the conductor divisibility by~\eqref{eq:conductor-residue}.

Suppose $R_f=0$.
By~\eqref{eq:conductor-length}, Theorem~\ref{thm:normalization-symmetry}\,\textup{(3)} applies at each closed point $P'$ of $Z_e$ with $d=w_{P'}$.
Since $q\mid c(P')$, summing the local functional equations with residue degree weights gives
\[
 \LL_{\pi_e}(\lambda)-\LL_{\pi_e}(-\lambda)
 =\lambda\sum_{P'\in (Z_e)_{\mathrm{cl}}}w_{P'}c(P')=2\Delta_e\lambda.
\]
As $qN=2\Delta_e$, this makes $\Xi_{\pi_e}$ even on $\mathbb R$ and hence on $\mathbb C$.
Taking higher odd derivatives of~\textup{(1)} at zero and using~\eqref{eq:odd-derivatives} gives \textup{(2)}.
Conversely, \textup{(2)} implies $H_f=0$ by real analyticity, so $R_f=0$.
\end{proof}

\begin{corollary}\label{cor:finite-modulus}
Let $G$ be a nonnegative integer such that $\Delta_e\le G$.
Given $q$ and $G$, the first $4G$ odd derivatives of $\LL_f$ at zero, starting with the third, determine $\Delta_e$ modulo $q(p-1)/2$.
\end{corollary}
\begin{proof}
Since $\lceil c(P')/q\rceil\le c(P')$, we have $\deg P\le2\Delta_e$ by~\eqref{eq:conductor-residue}.
By~\eqref{eq:reciprocal-loss}, $H_f$ is rational in $T$ with numerator and denominator of degree at most $4G$ and denominator nonzero at one.
If two covers have the same prescribed derivatives, the difference of their functions $H_f$ vanishes to order at least $8G+2$ at $\lambda=0$, hence at $T=1$.
Its numerator has degree at most $8G$, so the functions coincide.
Their limits $R_f$ therefore agree, so the result follows from~\eqref{eq:genus-congruence-proof}.
\end{proof}

\subsection{Geometric genus and smoothness}\label{subsec:smoothness}
Let $\bar\nu\colon\widetilde X\to X_{\bar k}$ be the normalization, and let $\delta_1,\ldots,\delta_s$ be the delta invariants of the singular points of $X_{\bar k}$.
Put $\Delta=g_X-g(\widetilde X)=\sum_i\delta_i$ and $\delta_{\max}=\max_i\delta_i$, with $\delta_{\max}=0$ if $X$ is smooth.
Let $V_e$ be the normalization of $X_{k_e}$, where $k_e=k^{1/q}$.
The isomorphism $k_e\to k$ given by $q$th powers identifies $V_e\to X_{k_e}$ with $Z_e\to X^{(q)}$.

\begin{lemma}\label{lem:stable-points}
Suppose $2\delta_{\max}<q(p-1)$.
Then $V_e$ is smooth, and the base change of $V_e\to X_{k_e}$ to $\bar k$ is $\bar\nu$.
At each point $P$ of $V_e$ above the support of the normalization quotient, the residue field is separable over $k_e$.
The $d=[\kappa(P):k_e]$ geometric points above $P$ map to distinct singularities with a common delta invariant $\delta$.
The completed inclusion at $P$ has conductor exponent $2\delta$.
\end{lemma}
\begin{proof}
Let $x$ be a non-smooth closed point of $X$ and put $r_x=[\kappa(x):k]_{\mathrm{sep}}$.
The $r_x$ geometric points above $x$ have the same delta invariant $\delta$.
The geometric singularity degree of Hilario and St\"ohr is $r_x\delta$ by~\cite[Remark~2.21(ii)]{HS}.
If $2\delta<q$, then $e\ge\log_p(2\delta+1)$, so $\kappa(\pi_e(x))/k$ is separable by~\cite[Theorem~1.1(i)]{HS}.

Suppose $q\le2\delta<q(p-1)$.
If $2\delta/(p-1)$ were a sum of consecutive powers of $p$, we would have $2\delta=p^b-p^a$ for integers $b>a\ge0$.
Then $b\ge e+1$, whence $2\delta\ge(p-1)p^{b-1}\ge(p-1)q$, a contradiction.
Thus the second bound in~\cite[Theorem~1.1(i)]{HS} applies, since $2\delta+1\le pq$ gives $e\ge\log_p(2\delta+1)-1$.
Again $\kappa(\pi_e(x))/k$ is separable.

By regularity, $Z_e$ is smooth at these points.
Over the twist of the smooth locus of $X$, the normalization is an isomorphism.
Hence $V_e$ is smooth and the base change of its normalization map to $\bar k$ is finite and birational with normal source.
By Proposition~\ref{prop:constant-normalization}, $q$th powers in the normalization lie in the original ring.
This inclusion persists over $\bar k$, so there is a unique point above each geometric singularity.
The residue extension under normalization is purely inseparable, and $\kappa(P)/k_e$ is separable.
Thus $P$ and its image have equal residue fields and each splits into $d$ conjugate points.
The normalization quotient at $P$ therefore has dimension $d\delta$ over $k_e$.
Formula~\eqref{eq:conductor-length} gives the conductor exponent $2\delta$.
\end{proof}

\begin{corollary}\label{cor:geometric-genus}
Suppose that $2g_X<q(p-1)$.
Then $\Delta_e=\Delta$, and the higher odd derivatives of $\LL_f$ at zero, together with $q$ and $g_X$, determine the geometric genus $g(\widetilde X)$.
\end{corollary}
\begin{proof}
Since $2\delta_{\max}\le2\Delta\le2g_X<q(p-1)$, Lemma~\ref{lem:stable-points} gives $\Delta_e=\Delta$.
By Theorem~\ref{thm:delta}\,\textup{(1)}, the higher odd derivatives and $q$ determine $\Delta_e$ modulo $q(p-1)/2$.
Since $0\le\Delta_e\le g_X<q(p-1)/2$, this determines $\Delta_e$ uniquely and hence gives $g(\widetilde X)=g_X-\Delta_e$.
\end{proof}

\begin{proof}[Proof of Theorem~\ref{thm:delta}\,\textup{(3)}]
Suppose that $2\delta_{\max}<q(p-1)$.
By Theorem~\ref{thm:inseparable-symmetry}, the higher odd derivatives of $\LL_f$ vanish at zero if and only if $R_f=0$, or equivalently, if and only if $\Xi_{\pi_e}$ is even.
These conditions hold precisely when $q\mid c(P)$ for every closed point $P$ of $Z_e$.
If $X$ is smooth, then $X^{(q)}$ is smooth and all conductor exponents vanish.

Conversely, if $X$ is not smooth, Lemma~\ref{lem:stable-points} gives a point $P$ with $c(P)=2\delta_i>0$ for some $i$.
Applying St\"ohr's divisibility theorem~\cite[Corollary~2.4]{Stohr} over a separable closure of $k$ gives $(p-1)\mid 2\delta_i$ (see~\cite[Remark~2.21(iii)]{HS}).
Since $q$ and $p-1$ are coprime, $q\mid c(P)$ would imply $q(p-1)\mid 2\delta_i$, contrary to $0<2\delta_i<q(p-1)$.
\end{proof}

\subsection{Sharpness of the recovery bounds}\label{subsec:sharp-genus}

A wild ramification point and a geometric cusp can contribute the same local loss.
Throughout this subsection let $k$ be any imperfect field of characteristic $p>0$ and fix $a\in k\setminus k^p$.
Put $B_p(w)=p^{-1}\sum_{j=0}^{p-1}w^j$.

\begin{lemma}\label{lem:matching-factors}
Let $q=p^e$ with $e\ge1$ and put $w=e^{-\lambda}$.
At rational points of the normalized twist the following local formulas hold.
\begin{enumerate}
\item For an Artin--Schreier equation $z^p-z=R$ at a pole of order $n$ prime to $p$, the separable factor is $e^{-\LL_P^{\mathrm{sep}}(\lambda)}=B_p(w^{n+1})$.
\item For the completed inclusion $k[[u^p,u^{q+1}]]\subset k[[u]]$ the normalization factor is $e^{-\LL_P^{\mathrm{ins}}(\lambda)}=B_p(w^q)$.
\end{enumerate}
\end{lemma}
\begin{proof}
For a parameter $T$ downstairs, the pole forces total ramification with $v_P(T)=p$ and $v_P(z)=-n$.
Choose $1\le b<p$ and an integer $c$ with $pc-nb=1$.
Then $s=T^c z^b$ is a uniformizer and $1,s,\ldots,s^{p-1}$ form an integral basis by their distinct valuations modulo $p$.
The conjugates $s_i=T^c(z+i)^b$ for $i\in\mathbb F_p$ have pairwise differences of valuation $pc-n(b-1)=n+1$.
Use the powers of $1\otimes s-s_0\otimes1$ as a basis in the source of the Dedekind embedding.
Dividing column $j$ by $s^{j(n+1)}$ gives a Vandermonde matrix invertible modulo the maximal ideal.
This gives the exponents $j(n+1)$ for $0\le j<p$.

For the second assertion, a basis of the smaller ring over $k[[u^q]]$ consists of
\[
 u^{j(q+1)+pi}\qquad(0\le j<p,\ 0\le i<q/p).
\]
Since $j+pi$ runs once through $0,\ldots,q-1$, each Smith exponent $j$ occurs $q/p$ times.
Rescaling by $q$ gives the formula.
\end{proof}

Let $P$ lie above a pole of order $q-1$ in Lemma~\ref{lem:matching-factors}\,\textup{(1)} and let $P'$ lie above the cusp in part~\textup{(2)}.
Since $p\nmid(q-1)$, taking $n=q-1$ gives
\[
 e^{-\LL_P^{\mathrm{sep}}(\lambda)}
 =e^{-\LL_{P'}^{\mathrm{ins}}(\lambda)}
 =\frac1p\sum_{j=0}^{p-1}e^{-jq\lambda}.
\]

\begin{proposition}\label{prop:sharp-modulus}
For every $q=p^e$ with $e\ge1$ there are two covers of $\mathbb P^1_k$ of separable degree $p$ and inseparable degree $q$ with the same global loss and arithmetic genus $q(p-1)/2$.
Their genus drops $\Delta_e$ are $q(p-1)/2$ and zero, respectively, and both normalized twists are smooth.
The first source has a single geometric cusp with $2\delta_{\max}=q(p-1)$, whereas the second is smooth.
These covers show that the following bounds are sharp.
\begin{enumerate}
\item The modulus $q(p-1)/2$ in Theorem~\ref{thm:delta}\,\textup{(1)}.
\item The bound $2\delta_{\max}<q$ for recovering the geometric delta invariants in Theorem~\ref{thm:delta}\,\textup{(2)} when $p=2$.
\item The bound $2\delta_{\max}<q(p-1)$ for detecting smoothness in Theorem~\ref{thm:delta}\,\textup{(3)}.
\item The bound $2g_X<q(p-1)$ for recovering the geometric genus in Corollary~\ref{cor:geometric-genus}.
\end{enumerate}
\end{proposition}
\begin{proof}
Take the regular projective model of $y^p=a+x^{q+1}$.
The right hand side has nonzero differential even over $\bar k$, so the curve is geometrically integral.
The affine equation is smooth away from $x=0$, where the quotient by $x$ is a field and the local ring is regular.
The pole order $q+1$ is prime to $p$, so the point above infinity is rational and smooth.
The $q$th twist has birational parametrization $x'=z^p$, $y'=a^{q/p}+z^{q+1}$.
The only geometric singularity is a cusp with completed ring $\bar k[[z^p,z^{q+1}]]$.
Compose normalized Frobenius with $t=z^p-z$ on the $z$-line.

For the other cover use the smooth projective model of $z^p-z=t+t^{1-q}$.
This curve is defined over $\mathbb F_p$, so we may compose relative $q$-power Frobenius with the map to the $t$-line.
The poles have orders one and $q-1$, and the separable factor is unramified elsewhere.
By Lemma~\ref{lem:matching-factors}, both covers satisfy
\[
 e^{-\LL_f(\lambda)}=B_p(e^{-2\lambda})B_p(e^{-q\lambda}).
\]
The first cover has normalization loss of slope $q(p-1)/2$, and the second has zero normalization loss.
Theorem~\ref{thm:rh} gives arithmetic genus $q(p-1)/2$ for both.
Thus their genus drops differ by exactly the modulus $q(p-1)/2$.
Their geometric genera are zero and $q(p-1)/2$, respectively, so even the full loss and the arithmetic genus do not determine the geometric genus when $2g_X=q(p-1)$.

The unique cusp of the first curve accounts for its entire genus drop, so $2\delta_{\max}=q(p-1)$.
Since $B_p(w)=w^{p-1}B_p(w^{-1})$, its normalization loss satisfies
\[
 \LL_{\pi_e}(\lambda)-\LL_{\pi_e}(-\lambda)=q(p-1)\lambda.
\]
Thus all odd derivatives of order at least three vanish at zero despite the cusp, and by~\eqref{eq:odd-derivatives} they still vanish after arbitrary separable postcomposition.
When $p=2$, the two covers have identical loss but distinct multisets of geometric delta invariants, $\{q/2\}$ and $\varnothing$.
\end{proof}

The same cusp shows that the threshold $q>2C$ in Theorem~\ref{thm:separation} is sharp.
In characteristic two, take $\pi_e$ on the regular projective model of $y^2=a+x^{q+1}$ and let $h$ be the separable double cover of the $t$-line given by $z^2+z=t^{q-1}$.
The only contributions come from the rational cusp on the twist and the pole at infinity, respectively.
By Lemma~\ref{lem:matching-factors},
\[
 e^{-\LL_{\pi_e}(\lambda)}=e^{-\LL_h(\lambda)}
 =\frac{1+e^{-q\lambda}}2.
\]
Thus $C=q/2$, and for $f=\pi_e,h$ we have $-\LL_f''(0)=C^2$ and $M_f(d)=C-d\log\cosh(C/d)$ for every $d>0$.
\par

\subsection{Equal losses and different geometric genera}\label{subsec:equal-losses}

Throughout this subsection let $k_0=\overline{\mathbb F}_2$, $k=k_0(a)$ with $a$ transcendental and $B=B_2$.

\begin{theorem}\label{thm:degree-four}
For every $m\ge1$ there are $m+1$ covers of $\mathbb P^1_k$ of degree four and inseparable degree two.
Their sources are regular projective geometrically integral curves of arithmetic genus $2m$ with geometric genera $0,1,\ldots,m$ and $\delta_{\max}=1$.
All these covers have the same global loss
\[
 \LL_f(\lambda)=-(2m+1)\log\frac{1+e^{-2\lambda}}{2}.
\]
More precisely, for each closed point $Q$ of $\mathbb P^1_k$, the sum
\[
 \sum_{P\in h^{-1}(Q)}[\kappa(P):k]\,\LL_{\Phi_P,v_P}(\lambda)
\]
is the same for all these covers, where $h$ is the separable factor of $f$.
\end{theorem}
\begin{proof}
We give the construction for every power $q\ge2$ of two and take $q=2$ at the end.
Choose distinct $b_1,\ldots,b_m\in k_0$ and a subset $S\subseteq\{1,\ldots,m\}$ of size $r$.
Let $C_S$ be the smooth projective model over $k_0$ of
\[
 z^2+z=t+\sum_{i\in S}(t-b_i)^{1-q},
 \qquad Q_S(t)=\prod_{i\notin S}(t-b_i).
\]
The simple pole at infinity ensures that this is a geometrically integral double cover of the $t$-line.
Over $k$ let $X_S$ be the regular projective model obtained by adjoining
\[
 y^2=a+tQ_S(t)^q.
\]
Since $t$ is separating on $C_S$, the differential $Q_S^q\,dt$ of the right hand side is nonzero even over $\bar k$.
Thus $X_S$ is geometrically integral and has degree two over $C_S$.

Put $K=k(X_S)$.
We have $kK^2=k(C_S)$ since $t=(y^2-a)/Q_S^q$ and $z$ is recovered from $z^2$ and $t$.
Taking $(q/2)$th powers and adjoining $k$ gives $kK^q=k\,k(C_S)^{q/2}$.
Since $C_S^{(q/2)}$ is smooth and projective, it is the normalization of $X_S^{(q)}$ over $k$.
Hence $f_S$ given by $t^{q/2}$ has inseparable degree $q$ and separable degree two.
The separable factor is unramified away from the poles, since the derivative in $z$ is one.
The pole at infinity contributes $B(e^{-2\lambda})$ and the $r$ finite poles each contribute $B(e^{-q\lambda})$ by Lemma~\ref{lem:matching-factors}.
The separable loss has slope $1+rq/2$, so Riemann--Hurwitz gives $g(C_S)=rq/2$.
This is the geometric genus of $X_S$ since the normalized twist is smooth.

We locate the geometric singularities using $d(tQ_S^q)=Q_S^q\,dt$.
For $i\notin S$ there are two unramified points above $b_i$ on $C_S$, and the differential has order $q$ at each.
For $i\in S$ there is one point above $b_i$.
Writing $T=t-b_i$, the parameter $s=T^{q/2}z$ satisfies
\[
 s^2+T^{q/2}s=T+T^q H(T),\qquad H(T)\in k_0[[T]].
\]
Differentiation gives $T^{q/2}ds$ equal to a unit times $dT$, since the coefficient of $dT$ has constant term one.
Thus $dt$ has order $q$ at this point as well.
There are no other finite zeros.

At each of these $2m-r$ points the residue of $a+tQ_S^q$ lies in $a+k_0$ and is nonsquare.
A local parameter of $C_S$ therefore generates the maximal ideal upstairs, so the finite model is regular there.
It is smooth at every other finite point by the differential calculation.
At infinity the square of $y/Q_S^{q/2}+z$ is
\[
 a/Q_S^q+z+\sum_{i\in S}(t-b_i)^{1-q}.
\]
This has a simple pole since $z$ does, so the unique point above infinity is rational and smooth on the regular model.

At each finite zero, the first odd exponent of $tQ_S^q$ in a local parameter $s$ is $q+1$.
On the $q$th twist the coefficients are squares.
Translating the dependent variable removes the even powers and leaves $s^{q+1}$ times a unit in $k[[s^2]]$ which is itself a square in $k[[s]]$.
Dividing by its square root gives the completed inclusion $k[[u^2,u^{q+1}]]\subset k[[u]]$ with $s=u^2$.
The same calculation holds over $\bar k$, so each cusp has delta invariant $q/2$.
Lemma~\ref{lem:matching-factors} now yields
\begin{equation}\label{eq:equal-losses}
 e^{-\LL_{f_S}(\lambda,\mu)}
 =B(e^{-2\lambda})B(e^{-q\lambda})^r B(e^{-q\mu})^{2m-r}.
\end{equation}
The genus drop is $\partial_\mu\LL_{f_S}(0,0)=(2m-r)q/2$, so the arithmetic genus is $rq/2+(2m-r)q/2=mq$.

On the diagonal $\mu=\lambda$, each $b_i^{q/2}$ contributes $B(e^{-q\lambda})^2$ to~\eqref{eq:equal-losses}.
If $i\in S$, the ramification and the cusp each contribute one factor at the same point.
If $i\notin S$, the two unramified points each contribute one factor from a cusp.
The only other contribution is $B(e^{-2\lambda})$ at infinity.
Thus the sum of the local losses above each target point is independent of $S$ for all $2^m$ choices of the finite branch locus.
Taking $q=2$ and one subset of each size $0\le r\le m$ proves the theorem.
\end{proof}

\begin{example}[An \'etale and a wild separable factor]\label{ex:etale-wild}
The hypothesis of tameness in Theorem~\ref{thm:recovery} cannot always be checked from $\LL_f$.
Consider the smooth projective curve $C$ over $\mathbb F_2$ given by
\[
 s=t^2+t,\qquad z^2+z=1/s.
\]
The translation $(t,z)\mapsto(t+1,z+1)$ fixes no finite point and exchanges the two points at infinity.
The quotient $h_0\colon C\to Y$ is therefore \'etale of degree two.
With $b=z+t$ the quotient has equation $b^2+b=1/s+s$, since adjoining $t$ recovers $z$.

Over $k$ let $X_0$ be the regular projective model obtained from $C$ by adjoining $y^2=a+t$.
As above, $k\,k(X_0)^2=k(C)$, so the normalized second twist is $C$.
At the two simple poles of $1/s$ the differential $dt$ has order two by the preceding parameter calculation with $q=2$.
The residue of $a+t$ is nonsquare at each point, and both poles of $t$ are simple and rational.
Thus the same local calculation gives two geometric cusps, each with delta invariant one, and no other singularities.
Composing normalized Frobenius with $h_0$ gives a cover $f_0$ of $Y_k$.

For a second cover take the smooth projective model $C_1$ of $Z_1^2+Z_1=1/(s-1)$ over $Y$.
The fibre $s=1$ on $Y$ consists of two unramified rational points since $b^2+b=0$ there.
Hence $C_1\to Y$ is wildly ramified at exactly two simple poles.
Both curves descend to $\mathbb F_2$, so we can compose relative Frobenius on $(C_1)_k$ with this double cover to obtain $f_1$.
By Lemma~\ref{lem:matching-factors},
\[
 e^{-\LL_{f_0}(\lambda,\mu)}=B(e^{-2\mu})^2,\qquad
 e^{-\LL_{f_1}(\lambda,\mu)}=B(e^{-2\lambda})^2.
\]
The two covers have the same global loss, although their separable factors have different ramification.
\end{example}

\section{Recovery of geometric singularities}\label{sec:derivatives}
\subsection{Recovery of the individual delta invariants}\label{subsec:delta-recovery}
Let $f=h\circ\pi_e$ be a finite cover of regular projective integral curves over a field $k$ of characteristic $p>0$, with geometrically integral source $X$ and inseparable degree $q=p^e>1$.
Here $\pi_e$ is the normalized relative Frobenius and $h$ is separable.
Put $k_e=k^{1/q}$ and let $V_e$ be the normalization of $X_{k_e}$.
As in~\eqref{eq:reciprocal-loss}, write $T=e^{-q\lambda}$, $P(T)=e^{-\LL_{\pi_e}(\lambda)}$ and $P^*(T)=T^{\deg P}P(1/T)$.
We prove Theorem~\ref{thm:delta}\,\textup{(2)} whenever each geometric delta invariant $\delta_i$ satisfies either $2\delta_i<q$ or
\begin{equation}\label{eq:quadratic-range}
 p>2,\qquad q<2\delta_i<2q,\qquad p\nmid\delta_i.
\end{equation}

Suppose $2\delta_{\max}<\min\{2q,q+p(p-2)\}$.
For $p=2$ this gives $2\delta_{\max}<q$.
For odd $p$, equality $2\delta_i=q$ is impossible.
If $p\mid\delta_i$, then $p(p-1)\mid 2\delta_i$ by local divisibility.
The least multiple of $p(p-1)$ strictly above $q$ is $q+p(p-2)$ since $q/p\equiv1\bmod(p-1)$.
Thus the stated bound suffices.

\begin{lemma}\label{lem:geometric-factorization}
Suppose each $\delta_i$ satisfies $2\delta_i<q$ or~\eqref{eq:quadratic-range}.
Let $a_{ij}$ for $1\le j\le q$ be the Smith exponents of the completed geometric normalization at $x_i$ over $\bar k[[t^q]]$, where $t$ is a uniformizer upstairs.
Then
\begin{equation}\label{eq:geometric-factors}
 P(T)=\prod_{i=1}^s\frac{F_i(T)}q,\qquad
 F_i(T)=\sum_{j=1}^q T^{a_{ij}}.
\end{equation}
Each $F_i$ is irreducible over $\mathbb Q$ and has strictly positive coefficients.
Its constant coefficient exceeds its leading coefficient.
Moreover,
\[
 F_i(1)=q,\qquad F_i'(1)=\delta_i,\qquad \deg F_i=\lceil 2\delta_i/q\rceil\le2.
\]
In particular, $P$ and $P^*$ are coprime.
\end{lemma}
\begin{proof}
Since $2\delta_{\max}<q(p-1)$, Lemma~\ref{lem:stable-points} applies.
At $P'\in V_e$ above a singularity, the residue extension is separable of degree $d=[\kappa(P'):k_e]$.
After base change to $\bar k$, a uniformizer at $P'$ remains a uniformizer at each of the $d$ points above it, and the normalization quotient splits into $d$ conjugate summands.
Thus the Smith list at $P'$ consists of $d$ copies of the geometric list by Lemma~\ref{lem:intrinsic-loss}, and the weight $d$ in~\eqref{eq:loss-decomposition} gives one factor per geometric point.

The identities at one follow from the rank and the colength formula~\eqref{eq:normalization-colength}.
The conductor exponent is $2\delta_i$ by Lemma~\ref{lem:stable-points}, so the largest exponent is $\lceil 2\delta_i/q\rceil$.
If $2\delta_i<q$, then $F_i=q-\delta_i+\delta_i T$.
Otherwise write $F_i=A+BT+CT^2$, where $C>0$ and $A-C=q-\delta_i>0$.
By Theorem~\ref{thm:normalization-symmetry}\,\textup{(1)} with $m=2$, each of the $A$ zero exponents is paired with a positive exponent.
Thus $A\le B+C$, so $B\ge A-C=q-\delta_i>0$.
A factorization over $\mathbb Q$ would give $F_i=(a+bT)(c+dT)$ with positive integers $a,b,c,d$ by Gauss's lemma, since $F_i$ has no nonnegative real root.
Both $a+b$ and $c+d$ exceed one and their product is $p^e$.
Hence $p$ divides $F_i'(1)=b(c+d)+d(a+b)$, contrary to~\eqref{eq:quadratic-range}.
Reciprocation reverses the strict inequality between the constant and leading coefficients of each irreducible factor, so $P$ and $P^*$ are coprime.
\end{proof}

Put $B(u)=P(u^q)$. We can recover $P$ and the multiset of delta invariants from either $B(u)$ or $B(u)B(u^{-1})$.
If the given polynomial or Laurent polynomial is constant, then $P=1$ and the multiset is empty.
Otherwise, the constant and linear coefficients of $P$ are both positive, so the least positive exponent in either expression is $q$.
Setting $T=u^q$ and clearing any pole at zero gives $P(T)$ or $P(T)P^*(T)$.
In either case the irreducible factors over $\mathbb Q$ with constant coefficient greater than leading coefficient, normalized to take value $q$ at one, are exactly the $F_i$ with multiplicity.
They recover $P$ by~\eqref{eq:geometric-factors} and $\delta_i=F_i'(1)$.

\begin{proof}[Proof of Theorem~\ref{thm:delta}\,\textup{(2)}]
By~\eqref{eq:odd-rational}, the higher odd derivatives determine the rational function
\[
 u^{-R_f}J_f(u)=\frac{P(u^q)}{P^*(u^q)}.
\]
By Lemma~\ref{lem:geometric-factorization}, $P$ and $P^*$ are coprime, and a B\'ezout identity remains valid after substituting $T=u^q$.
The numerator in lowest terms, normalized to equal one at $u=1$, is therefore $B(u)$.
The preceding argument recovers the delta invariants and, if $X$ is not smooth, $q$.
Since $\LL_{\pi_e}(\lambda)=-\log B(e^{-\lambda})$, subtracting this loss from $\LL_f$ gives $\LL_h$.

For fixed $q$, we recover the multiplicities of the $F_i$ by solving a linear system.
Let $\mathcal U$ be the finite set of polynomials of degree one or two that are irreducible over $\mathbb Q$ and have strictly positive integer coefficients summing to $q$, with the constant coefficient greater than the leading coefficient.
If $p=2$, restrict $\mathcal U$ to linear polynomials since $2\delta_{\max}<q$.
Put $L=\sum_{F\in\mathcal U}\deg F$.
For $F\in\mathcal U$, put $\ell_F(\lambda)=-\log(F(e^{-q\lambda})/q)$ and let $n_F$ count the indices $i$ with $F_i=F$.
By~\eqref{eq:odd-derivatives} and~\eqref{eq:geometric-factors},
\begin{equation}\label{eq:delta-reconstruction}
 \LL_f^{(2r+1)}(0)=\sum_{F\in\mathcal U}n_F\,\ell_F^{(2r+1)}(0)\qquad(1\le r\le L).
\end{equation}
The coefficient matrix has full column rank.
Indeed, suppose $(x_F)_F$ lies in its kernel and put $H_F(\lambda)=\ell_F'(\lambda)+\ell_F'(-\lambda)-2\ell_F'(0)$.
Then $\sum_F x_F H_F$ is even and vanishes to order at least $2L+2$ at $\lambda=0$.
By the calculation in~\eqref{eq:reciprocal-loss}, multiplying this sum by $\prod_{F\in\mathcal U}FF^*$ gives a polynomial in $T=e^{-q\lambda}$ of degree at most $2L$.
Its order of vanishing at $T=1$ exceeds its degree, so $\sum_F x_F H_F=0$.
The polynomials $F$ and $F^*$ for $F\in\mathcal U$ are pairwise coprime since they are irreducible, all take the value $q$ at one and reciprocation reverses the strict coefficient inequality.
The residue of $\sum_F x_F H_F$ at any root $T=\alpha$ of $F$ is therefore $q\alpha x_F$, so $x_F=0$.
Solving~\eqref{eq:delta-reconstruction} gives the multiset by taking $n_F$ copies of $F'(1)$ for each $F\in\mathcal U$.
\end{proof}

\begin{example}\label{ex:delta-reconstruction}
Let $k=\overline{\mathbb F}_2(a)$ with $a$ transcendental and put $Q(x)=x(x-1)(x-b)^2$ for $b\in\overline{\mathbb F}_2\setminus\{0,1\}$.
Let $X$ be the regular projective model of $y^2=a+xQ(x)^2$ and take $f=\pi_3$, so $q=8$.
Since $a$ is nonsquare, the affine model is regular above the roots of $Q$.
It is smooth elsewhere, and the pole of order nine gives a smooth point at infinity.
Over $\bar k$, the parametrization $x=t^2$, $y=\sqrt a+tQ(t^2)$ gives the completed local ring $\bar k[[u^2,u^{2d+1}]]$ above a root $c$ of multiplicity $d$, where $u=t-\sqrt c$.
Thus the three cusps have delta invariants $1,1,2$.

By Lemma~\ref{lem:geometric-factorization}, a cusp with $2\delta<8$ contributes the polynomial $F_\delta(T)=8-\delta+\delta T$ and the loss $\ell_\delta(\lambda)=-\log(F_\delta(e^{-8\lambda})/8)$.
Differentiating $\LL_f=2\ell_1+\ell_2$ at zero gives $132$, $-5520$ and $40992$ for the third, fifth and seventh derivatives, respectively.

We now recover the geometric delta invariants from these three derivatives alone, assuming $q=8$ and $2\delta_{\max}<8$.
For $\delta=1,2,3$, let $n_\delta$ count the geometric singularities with delta invariant $\delta$.
The entry in row $r$ and column $\delta$ of the coefficient matrix in~\eqref{eq:delta-reconstruction} is $\ell_\delta^{(2r+1)}(0)$.
The system becomes
\[
 \begin{pmatrix}
 42&48&30\\
 -840&-3840&-3480\\
 -216048&473088&824880
 \end{pmatrix}
 \begin{pmatrix}n_1\\n_2\\n_3\end{pmatrix}
 =
 \begin{pmatrix}132\\-5520\\40992\end{pmatrix}.
\]
The solution $(n_1,n_2,n_3)=(2,1,0)$ shows that two singularities have delta invariant $1$ and one has delta invariant $2$, recovering the multiset $\{1,1,2\}$.
\end{example}

\medskip
For $2\delta_{\max}<q$, Theorem~\ref{thm:normalization-symmetry}\,\textup{(2)} gives the zeros of $\Xi_{\pi_e}$ in $0\le\operatorname{Im}z<2\pi/q$, counted with multiplicity,
\[
 z_i=-\frac1q\log\frac{q-\delta_i}{\delta_i}+\frac{\pi\mathrm i}{q},
 \qquad
 \delta_i=\frac{q}{1+e^{-q\operatorname{Re}z_i}}.
\]
These zeros lie in the open left half-plane, and for fixed $q$ their real parts determine the $\delta_i$.

At the boundary $2\delta=q$, the zeros reach the imaginary axis, and the normalization contribution can become indistinguishable from a ramification contribution.

\begin{example}\label{ex:zero-collision}
Suppose $p=2$ and $q=4$.
The normalized weighted ranks of a geometric cusp $y^2=x^{2\delta+1}$ with $\delta=1$ or $2$ and an Artin--Schreier pole of order three are respectively
\[
 W_\delta(z)=\frac{4-\delta+\delta e^{-4z}}4,
 \qquad
 W_{\mathrm{sep}}(z)=\frac{1+e^{-4z}}2.
\]
The zeros of $W_1$ lie on the line $\operatorname{Re}z=-\tfrac14\log 3$, whereas those of $W_{\mathrm{sep}}$ lie on the imaginary axis.
At the boundary $\delta=2$, we have $W_2=W_{\mathrm{sep}}$ by Lemma~\ref{lem:matching-factors}.
Centering leaves the zeros unchanged (Figure~\ref{fig:zero-collision}).
\end{example}

\begin{center}
\begin{minipage}{\linewidth}
\centering
\captionsetup{type=figure}
\begin{tikzpicture}[font=\small,>=stealth,
  cusp/.style={fill=red!75!black},
  pole/.style={draw=blue!70!black,line width=1pt}]
\foreach \shift/\d/\realpart in {0/1/-1.098612,7.4/2/0}{
  \begin{scope}[xshift=\shift cm,x=2cm,y=.52cm]
    \node at (-.48,5.1) {\textbf{Cusp with $\delta=\d$}};
    \draw[->,black!65] (-1.85,0) -- (.9,0) node[right] {$4\operatorname{Re}z$};
    \draw[->,black!65] (0,-3.8) -- (0,4.1) node[right] {$4\operatorname{Im}z/\pi$};
    \ifnum\d=1
      \draw[densely dashed,black!40] (\realpart,-3.7) -- (\realpart,3.7);
      \node[below,fill=white,inner sep=1pt] at (\realpart,0) {$-\log 3$};
    \fi
    \node[below right,inner sep=2pt] at (0,0) {$0$};
    \foreach \j in {-3,-1,1,3}{
      \draw[pole] (0,\j) circle[radius=3.6pt];
      \fill[cusp] (\realpart,\j) circle[radius=1.9pt];
      \node[right=4pt] at (0,\j) {$\j$};
    }
  \end{scope}
}
\fill[cusp] (.8,-2.45) circle[radius=1.9pt] node[right=4pt] {Cusp};
\draw[pole] (3.1,-2.45) circle[radius=3.6pt] node[right=4pt] {Artin--Schreier pole};
\end{tikzpicture}
\caption{Zeros of the centered weighted ranks in Example~\ref{ex:zero-collision}.}\label{fig:zero-collision}
\end{minipage}
\end{center}

More generally, the even derivatives suffice when the zeros of the two factors can be separated.

\begin{corollary}\label{cor:even-recovery}
In the setting of Theorem~\ref{thm:delta}\,\textup{(2)}, suppose that for every closed point $P$ of $Z_e$, the ring $\OO_{E_P}$ is monogenic over $\OO_{F_{h(P)}}$ or the corresponding residue extension is separable.
Then the derivatives $\LL_f^{(2r)}(0)$ for $r\ge1$ determine the bivariate loss and the multiset of geometric delta invariants without prior knowledge of $q$.
If $X$ is not smooth, they also determine $q$.
\end{corollary}
\begin{proof}
For $g=f,h,\pi_e$, put $S_g(z)=W_g(z)W_g(-z)$, where $W_g$ is the entire exponential sum extending $e^{-\LL_g}$.
The even derivatives determine $S_f$ through the Taylor series of $\log S_f$ at zero.
By Theorem~\ref{thm:weighted-rank}\,\textup{(2)}, all zeros of $S_h$ are imaginary.
Since $P$ and $P^*$ are coprime, $P$ has no root on the unit circle, so $S_{\pi_e}$ has no imaginary zeros.
Thus the imaginary zeros of $S_f$, with multiplicities, determine $S_h$ by Hadamard factorization, since $S_h$ is even, has order at most one and satisfies $S_h(0)=1$.

With $u=e^{-z}$, the quotient $S_f/S_h=B(u)B(u^{-1})$ recovers $\LL_{\pi_e}$, the delta invariants and, for nonsmooth $X$, $q$ by the argument following Lemma~\ref{lem:geometric-factorization}.
Finally, the functional equation and the positive limit of $W_h$ at $+\infty$ give
\[
 \LL_h(\lambda)=\lambda\LL_h'(0)-\tfrac12\log S_h(\lambda),
 \qquad
 \LL_h'(0)=\lim_{\lambda\to+\infty}\frac{\log S_h(\lambda)}{2\lambda}.
 \qedhere
\]
\end{proof}

\subsection{Sharpness in odd characteristic}

Even when the separable factor is the identity, a single cusp can contribute the same loss as two smaller cusps.

\begin{proposition}\label{prop:split}
Let $p$ be an odd prime, $q=p^e$ with $e\ge2$ and $k=\overline{\mathbb F}_p(a)$ with $a$ transcendental.
Put $l=q/p$ and $b=(p-1)l/2$.
There are two purely inseparable covers of $\mathbb P^1_k$ of degree $q$ with the same loss and respective multisets of geometric delta invariants
\[
 \{2b\}\qquad\text{and}\qquad\{b,b\}.
\]
Thus for $q=p^2$ the bound in Theorem~\ref{thm:delta}\,\textup{(2)} is sharp, since $4b=2p(p-1)=q+p(p-2)$.
\end{proposition}
\begin{proof}
Take the regular projective models
\[
 y^p=a+x Q(x)^l,\qquad Q=x^2\quad\text{or}\quad Q=x(x-1).
\]
Here $p\mid l$.
The derivative in $x$ is $Q^l$, so the curves are geometrically integral and smooth off the zeros of $Q$ and infinity.
At each zero, the fibre has residue field $k(a^{1/p})$ and the base parameter generates the maximal ideal upstairs.
The pole order $1+2l$ is prime to $p$, so the point at infinity on the regular model is rational and smooth.
The $q$th twist has parametrization $x'=z^p$, $y'=a^{q/p}+z Q(z^p)^{l/p}$.
It is birational, so both normalized twists are projective lines.
For each curve take the normalized Frobenius map $\pi_e$ as the cover.
At a root of multiplicity $d=1,2$, translate $z$ by the root and write $u$ for the result.
Subtracting the constant and the term in $k[[u^p]]$ from $y'$ leaves $u^{dl+1}$ times a unit in $k[[u^p]]$.
The completed ring is $k[[u^p,u^{dl+1}]]$.

Over $k[[u^q]]$ use the basis $u^{j(dl+1)+pi}$ for $0\le j<p$ and $0\le i<l$.
The residues of the exponents modulo $q$ are distinct.
Their Smith exponents are
\[
 \left\lfloor\frac{j(dl+1)+pi}{q}\right\rfloor
 =\left\lfloor\frac{jd+\lfloor i/(l/p)\rfloor}{p}\right\rfloor.
\]
Indeed, writing $i=(l/p)v+w$ leaves a remainder $pw+j<l$.
Each pair $(j,v)$ in $\{0,\ldots,p-1\}^2$ occurs $l/p$ times.
For $d=1$ the counts for $j+v<p$ and $j+v\ge p$ are $p(p+1)/2$ and $p(p-1)/2$.
For $d=2$ the counts for $2j+v<p$ and $2j+v\ge2p$ are $((p+1)/2)^2$ and $((p-1)/2)^2$, by summing the positive odd integers in the corresponding rows.
Consequently, with $T=e^{-q\lambda}$ the local exponential factors are
\[
 U(T)=\frac{p+1+(p-1)T}{2p}
 \quad\text{and}\quad U(T)^2
\]
respectively.
Both global products equal $U(T)^2$, while the local losses have initial slopes $b$ for $d=1$ and $2b$ for $d=2$.
The normalized twists are smooth, so these are the geometric delta invariants.
\end{proof}

\section{General covers and recovery under tame ramification}\label{sec:general-rh}
Let $f=h\circ\pi\colon X\to Z\to Y$ be a finite cover of regular projective integral curves over $k$, with $\pi$ purely inseparable of degree $q$ and $h$ separable of degree $n_s$.
If $T=X^{(q)}$ is nonreduced, normalizing its reduction discards the nilpotents and need not recover $Z$.
We retain the nilpotents by filtering $\OO_T$ and account for the choice of $Z$ by a linear term in $\LL_\pi$.

\begin{theorem}[Riemann--Hurwitz for arbitrary finite covers]\label{thm:general-rh}
For every such $f$, the global loss $\LL_f=\LL_h+\LL_\pi$ constructed below is intrinsic and satisfies
\[
 \chi_k(X)=n_s\chi_k(Y)-\LL_f'(0).
\]
More precisely, $\LL_\pi'(0)=\chi_k(Z)-\chi_k(X)$.
If $X^{(q)}$ is reduced, then $\LL_f$ agrees with~\eqref{eq:global-loss} for every $\lambda\in\mathbb R$.
\end{theorem}

\subsection{The reduction of the twist and its filtration}
For $q=1$ we set $\LL_\pi=0$ as before.
For the construction assume $q=p^e>1$, where $p=\operatorname{char} k$, and identify $k'=k^{1/q}$ with $k$ by taking $q$th powers, so $X_{k'}$ identifies with $T$.
By Proposition~\ref{prop:constant-normalization}, $W=T_{\mathrm{red}}$ is integral and its normalization $\nu\colon V\to W$ has a unique point above each point of $W$.

\begin{lemma}\label{lem:twist-length}
At the generic point $\eta$ of $T$, put $A_\eta=\OO_{T,\eta}$.
The relative Frobenius factors uniquely as
\[
 F^{(q)}_{X/k}\colon X\xrightarrow{\pi}Z\xrightarrow{\rho}V\xrightarrow{\nu}W\hookrightarrow T,
 \qquad \deg\rho=\operatorname{length}_{A_\eta}A_\eta.
\]
\end{lemma}
\begin{proof}
Put $K=k(X)$ and choose $t\in K$ transcendental over $k$.
Every nonzero polynomial in $k'[t]$ has $q$th power in $k[t]$, so $k(t)\otimes_k k'=k'(t)$.
Thus $K\otimes_k k'$ has dimension $[K:k(t)]$ over $k'(t)$.
Its image under multiplication is the field $k'K$ since it is a finite-dimensional domain over $k'(t)$, and every element of the kernel has zero $q$th power.
Hence $K\otimes_k k'$ is local Artinian and equals $A_\eta$, with each composition factor isomorphic to $k'K$.
Taking $q$th powers identifies $k'K$ with $k(V)=kK^q\subseteq k(Z)$, the inclusion following from $[K:k(Z)]=q$ and pure inseparability.
This inclusion induces the unique finite map $\rho$ between the regular projective models, and the factorization follows by agreement at the generic point.
Writing $\ell=\operatorname{length}_{A_\eta}A_\eta$, we obtain
\[
 \ell[kK^q:k(t^q)]=\ell[k'K:k'(t)]=[K:k(t)]=[k(Z):k(t^q)],
\]
where the last equality follows from $[K:k(t^q)]=q[K:k(t)]$.
Thus $\deg\rho=\ell$.
\end{proof}

Let $\mathfrak m_\eta$ be the maximal ideal of $A_\eta$ and $m$ the least positive integer with $\mathfrak m_\eta^m=0$.
Contracting its powers to $\OO_T$ gives a canonical filtration
\[
 \OO_T=\II_0\supsetneq\II_1\supsetneq\cdots\supsetneq\II_m=0,
 \qquad \II_j(U)=\{s\in\OO_T(U):s_\eta\in\mathfrak m_\eta^j\}
\]
for nonempty open $U\subseteq T$.
Indeed, each twisted affine coordinate ring injects into $A_\eta$ by flat base change, and contraction commutes with localization.
Since $\II_1$ is the nilradical and $\II_1\II_j\subseteq\II_{j+1}$, the coherent quotients $\GG_j=\II_j/\II_{j+1}$ are sheaves on $W$, with $\GG_0=\OO_W$.
Each $\GG_j$ embeds in its generic fibre $\mathfrak m_\eta^j/\mathfrak m_\eta^{j+1}$, so it is torsion-free of positive rank for $0\le j<m$ by Nakayama's lemma.
Summing the dimensions of these fibres and applying Lemma~\ref{lem:twist-length} gives
\[
 \sum_{j=0}^{m-1}\operatorname{rank}\GG_j=\operatorname{length}_{A_\eta}A_\eta=\deg\rho.
\]

\subsection{The general Riemann--Hurwitz formula}
For a torsion-free coherent sheaf $\mathcal F$ of rank $r>0$ on $W$, put $\overline{\mathcal F}=\nu^*\mathcal F/\mathrm{torsion}$.
The map $\mathcal F\to\nu_*\overline{\mathcal F}$ is generically an isomorphism, hence injective with cokernel of finite length.
At each closed point $P$ of $V$, put $w_P=[\kappa(P):k]$ and write $\alpha_P\colon G_P=\widehat{\mathcal F}_{\nu(P)}\hookrightarrow E_P=\widehat{\overline{\mathcal F}}_P$ for the completed inclusion.
For a uniformizer $t$ of $B=\widehat{\OO}_{V,P}$, we have $k[[t^q]]\subseteq\widehat{\OO}_{W,\nu(P)}$ by Proposition~\ref{prop:constant-normalization}.
Since $E_P$ is free of rank $r$ over $B$ and $E_P/G_P$ has finite length, both modules are free of rank $rq w_P$ over $k[[t^q]]$ by Lemma~\ref{lem:intrinsic-loss}.
Using this ring to compute $\LL_{\alpha_P}$, define the normalization loss of $\mathcal F$ by
\[
 \LL_{\nu,\mathcal F}(\lambda)=r\sum_{P\in V_{\mathrm{cl}}} w_P\,\LL_{\alpha_P}(q\lambda).
\]
As in the proof of Lemma~\ref{lem:intrinsic-loss}, the dimensions $\dim_k E_P/(G_P+\mathfrak m_B^{qj}E_P)$ determine the Smith exponents independently of $t$, and $rq w_P\,\LL_{\alpha_P}'(0)=\dim_k(E_P/G_P)$.
Summing over $P$ gives
\begin{equation}\label{eq:layer-slope}
 \LL_{\nu,\mathcal F}'(0)=\chi_k(V,\overline{\mathcal F})-\chi_k(W,\mathcal F).
\end{equation}

The vector bundles $\EE=\bigoplus_{j=0}^{m-1}\overline{\GG}_j$ and $\rho_*\OO_Z$ on $V$ have the same rank $\deg\rho$.
By Riemann--Roch, replacing $\EE$ by $\rho_*\OO_Z$ changes the Euler characteristic by the degree of $\DetLine=\det(\rho_*\OO_Z)\otimes(\det\EE)^\vee$.
We therefore define
\begin{equation}\label{eq:general-loss}
 \LL_\pi(\lambda)=\sum_{j=0}^{m-1}\LL_{\nu,\GG_j}(\lambda)+\lambda\deg_k\DetLine.
\end{equation}

\begin{proof}[Proof of Theorem~\ref{thm:general-rh}]
For $q=1$ the assertion follows from Theorem~\ref{thm:rh}.
For $q>1$ the construction is intrinsic by the canonicity of the filtration and independence of the uniformizers.
Since $\sum_j\chi_k(W,\GG_j)=\chi_k(T)=\chi_k(X)$ by additivity and base change, summing~\eqref{eq:layer-slope} gives
\[
 \LL_\pi'(0)=\chi_k(V,\EE)-\chi_k(X)+\deg_k\DetLine
 =\chi_k(Z)-\chi_k(X),
\]
where the last equality uses Riemann--Roch and finiteness of $\rho$.
Applying Theorem~\ref{thm:rh} to $h$ gives the formula for $f$.
If $T$ is reduced, then $\rho$ is an isomorphism by Lemma~\ref{lem:twist-length} and $\GG_0=\OO_T$ is the only quotient.
Thus $\DetLine$ is trivial and~\eqref{eq:general-loss} agrees with the normalization term in~\eqref{eq:loss-decomposition}.
\end{proof}

\subsection{Consequences for recovery}\label{subsec:general-recovery}
For every $q\ge1$ we use the bivariate loss $\LL_f(\lambda,\mu)=\LL_h(\lambda)+\LL_\pi(\mu)$.

\begin{proposition}\label{prop:general-independence}
There is a polynomial $P_{X,q}$ depending only on $X$ and $q$, with $P_{X,q}(0)>0$ and $P_{X,q}(1)=1$, such that
\begin{equation}\label{eq:general-polynomial}
 \LL_\pi(\lambda)=a_f\lambda-\log P_{X,q}(e^{-q\lambda}),
 \qquad a_f=\lim_{\lambda\to+\infty}\LL_f'(\lambda).
\end{equation}
For $q>1$ we have $a_f=\deg_k\DetLine$, while $a_f=0$ and $P_{X,1}=1$ for $q=1$.
For two such covers $f_i\colon X\xrightarrow{\pi_i}Z_i\xrightarrow{h_i}Y_i$ of the same inseparable degree $q$, we have
\[
 \LL_{\pi_1}(\lambda)-\LL_{\pi_2}(\lambda)=\lambda\bigl(\chi_k(Z_1)-\chi_k(Z_2)\bigr).
\]
In particular, $\LL_{f_1}^{(2r+1)}(0)=\LL_{f_2}^{(2r+1)}(0)$ for every $r\ge1$.
\end{proposition}
\begin{proof}
For $q>1$, exponentiating the negative sum of the normalization losses in~\eqref{eq:general-loss} gives a polynomial in $e^{-q\lambda}$ since the weights $rw_P$ are integers.
The polynomial depends only on $X$ and $q$ since the filtration is canonical, and $P_{X,q}(1)=1$ since all losses vanish at zero.
Its constant coefficient is positive since $G_P$ generates $E_P$ over $B$, so the least Smith exponent is zero.
Thus the derivatives of the normalization losses tend to zero at $+\infty$, as does $\LL_h'$ since each Dedekind embedding contains the unit in its image.
This proves~\eqref{eq:general-polynomial}, including the case $q=1$ when $\LL_\pi=0$.
For fixed $X$ and $q$, the polynomial terms cancel, and Theorem~\ref{thm:general-rh} gives the slope of the difference.
The higher odd derivatives agree by~\eqref{eq:odd-derivatives} applied to $h_1$ and $h_2$.
\end{proof}

The higher odd derivatives cannot detect the linear term in~\eqref{eq:general-polynomial}.
Its slope suffices to extend the genus congruence.

\begin{proposition}\label{prop:general-congruence}
In the setting of Theorem~\ref{thm:general-rh}, suppose $q=p^e>1$ and put $D_f=\chi_k(Z)-\chi_k(X)$.
The limit
\[
 R_f=\lim_{\lambda\to+\infty}\bigl(\LL_f'(\lambda)+\LL_f'(-\lambda)-2\LL_f'(0)\bigr)
\]
exists and is an integer determined by the higher odd derivatives of $\LL_f$ at zero.
Moreover, $(p-1)\mid 2D_f$ and
\begin{equation}\label{eq:general-congruence}
 \frac{2D_f}{p-1}\equiv\frac{q-1}{p-1}(R_f-2a_f)\pmod q.
\end{equation}
\end{proposition}
\begin{proof}
For $C=X,Z$, put $k_C=H^0(C,\OO_C)$, $d_C=[k_C:k]$ and $\gamma_C=\dim_{k_C}H^1(C,\OO_C)$.
Since $k(X)/k(Z)$ is purely inseparable, so is $k_X/k_Z$, and hence $d_X\equiv d_Z\pmod{p-1}$.
Tate's theorem~\cite[Corollary~1]{Tate} gives $(p-1)\mid 2(\gamma_X-\gamma_Z)$.
The divisibility of $2D_f$ follows from $\chi_k(C)=d_C(1-\gamma_C)$.

By Theorem~\ref{thm:general-rh}, the initial slope of $\LL_\pi(\lambda)-a_f\lambda$ is $D_f-a_f$.
The linear term cancels in~\eqref{eq:odd-quotient}, so the calculation in~\eqref{eq:odd-rational} applies to~\eqref{eq:general-polynomial} with $\Delta_e$ replaced by $D_f-a_f$.
Thus the higher odd derivatives determine $J_f$ by its germ at one, and
\[
 R_f=\lim_{u\to0^+}\frac{uJ_f'(u)}{J_f(u)}
 =\operatorname{ord}_{u=0}J_f=q\deg P_{X,q}-2(D_f-a_f).
\]
Multiplying $2D_f\equiv 2a_f-R_f\pmod q$ by $(q-1)/(p-1)$ yields~\eqref{eq:general-congruence}.
\end{proof}

When $X$ is geometrically integral, $a_f=0$ and $D_f=\Delta_e$, so~\eqref{eq:general-congruence} reduces to~\eqref{eq:genus-congruence-proof}.
The next example shows why $a_f$ is needed in general.

\begin{example}[Two purely inseparable covers of the same degree]\label{ex:change-constants}
Let $F=k(a^{1/p})$ with $a\in k\setminus k^p$ and $X=\mathbb P^1_F$.
The subfields $k(t^p)$ and $F(t^{p^2})$ of $F(t)$ define purely inseparable covers $\pi_1,\pi_2$ of degree $q=p^2$ with targets $\mathbb P^1_k$ and $\mathbb P^1_F$, respectively.
Since $F\otimes_{k,F_k^2}k\simeq k[\epsilon]/(\epsilon^p)$, the reduced twist is $\mathbb P^1_k$ and every normalization loss vanishes.
Thus~\eqref{eq:general-loss} and Theorem~\ref{thm:general-rh} give $\LL_{\pi_1}(\lambda)=(1-p)\lambda$ and $\LL_{\pi_2}(\lambda)=0$, since the targets have Euler characteristics $1$ and $p$ over $k$.
The first slope is negative, so integral lattice inclusions alone cannot yield the general formula.
All higher odd derivatives agree, yet $1-p$ and $0$ are distinct modulo $p^2(p-1)/2$.
\end{example}

\subsection{Recovery under tame ramification}\label{subsec:tame}

In Theorem~\ref{thm:recovery}, tame ramification contributes geometric sums whose roots have order prime to $p$.
We isolate these factors by comparing root multiplicities.

\begin{lemma}\label{lem:tame-loss}
Let $P$ be a closed point of $Z$ where $h$ is tame, of ramification index $m$.
Then
\[
 e^{-\LL_P^{\mathrm{sep}}(\lambda)}
 =\frac{1+w+\cdots+w^{m-1}}{m},
 \qquad w=e^{-\lambda}.
\]
\end{lemma}
\begin{proof}
Write $E=E_P$ and $F=F_{h(P)}$.
By~\eqref{eq:unramified-blocks}, the normalized weighted rank is unchanged on replacing $F$ by the maximal unramified subextension $F_0$ of $E/F$.
Then $E/F_0$ is totally ramified of degree $m$ prime to $p$.
For uniformizers $t$ of $E$ and $b$ of $F_0$, choose a unit $u$ of $F_0$ lifting the residue of $t^m/b$.
By Hensel's lemma $t^m/(bu)$ has an $m$th root in $E$.
Dividing $t$ by this root gives a uniformizer $z$ with $z^m=bu$.
The powers $1,z,\ldots,z^{m-1}$ form an integral basis by their distinct valuations modulo $m$.
The conjugates of $z$ are $\zeta z$ for $\zeta^m=1$.
Since the $m$th roots of unity have distinct residues, any two distinct conjugates differ by an element of valuation $e(L_P/E)$ in $L_P$.
Thus $c_r=1$ for $1\le r\le e(L_P/E)$ and $c_r=m$ thereafter.
By~\eqref{eq:conjugate-smith}, the Smith exponents are $j e(L_P/E)$ for $0\le j<m$.
Rescaling by $v_P$ gives $0,\ldots,m-1$, proving the formula.
\end{proof}

\begin{proof}[Proof of Theorem~\ref{thm:recovery}]
Put $w=e^{-\lambda}$ and $n_m=\sum_{P:\,e_P(h)=m}[\kappa(P):k]$ for $m>1$.
By Lemma~\ref{lem:tame-loss}, $e^{-\LL_h(\lambda)}=A(w)$ with
\[
 A(w)=\prod_{\substack{m>1\\p\nmid m}}
 \left(\frac{1+w+\cdots+w^{m-1}}{m}\right)^{n_m}.
\]
By~\eqref{eq:general-polynomial}, the global loss determines the limiting slope $a_f=\lim_{\lambda\to+\infty}\LL_f'(\lambda)$ and the polynomial
\[
 D(w)=e^{-\LL_f(\lambda)+a_f\lambda}=A(w)P_{X,q}(w^q).
\]
The even derivatives at zero determine the Laurent polynomial
\[
 S(w)=e^{-\LL_f(\lambda)-\LL_f(-\lambda)}=D(w)D(w^{-1}),
\]
since the linear terms cancel and the Taylor series at $\lambda=0$ determines its germ at $w=1$.
As $D(0)>0$, the largest exponent of $S$ is $\deg D$.
The factor $P_{X,q}(w^q)$ is a polynomial in $w^p$ since $p\mid q$ for $q>1$ and $P_{X,1}=1$.
For $r>1$ prime to $p$, take primitive complex roots of unity $\zeta$ and $\epsilon$ of orders $r$ and $p$, respectively.
The substitution $w\mapsto w^p$ is unramified at $\zeta$ and $\epsilon\zeta$ and sends them to the same point.
Thus the second factor of $D$ has equal multiplicities there, whereas $\epsilon\zeta$ has order $pr$ and is not a root of $A$.
Each geometric sum in $A$ has a simple zero at $\zeta$ exactly when $r\mid m$.
Since inversion on the unit circle is complex conjugation and $D$ has real coefficients, we obtain
\begin{equation}\label{eq:tame-inversion}
 \frac{\operatorname{ord}_\zeta S-\operatorname{ord}_{\epsilon\zeta} S}{2}
 \mathrel{=}\operatorname{ord}_\zeta D-\operatorname{ord}_{\epsilon\zeta}D
 =\sum_{r\mid m} n_m.
\end{equation}
All $m$ with $n_m>0$ are at most $1+\deg D$.
Descending through the integers prime to $p$ and subtracting the contributions from strict multiples gives every $n_m$.
Thus the even derivatives recover $A$ and hence $\LL_h$ without knowing either degree.
Subtracting $\LL_h$ from $\LL_f$ gives $\LL_\pi$, including its linear term.
\end{proof}

\end{document}